\documentclass[11pt,reqno]{amsart}
\usepackage[a4paper,hmargin=26.5mm,top=25mm,bottom=25mm,headheight=15pt,headsep=5mm]{geometry}
\usepackage{amsmath,amssymb,mathtools}
\IfFileExists{lmodern.sty}{%
  \usepackage[T1]{fontenc}
  \usepackage[nomath]{lmodern}
}{}
\usepackage{xcolor}
\definecolor{refink}{RGB}{32,64,167}
\usepackage[unicode,hyperfootnotes=false,bookmarksnumbered,colorlinks,allcolors=refink]{hyperref}
\hypersetup{
  pdftitle={Critical Points and Higher-Order Zeros of Eigenfunctions on Closed Surfaces},
  pdfsubject={Spectral geometry of closed surfaces},
  pdfkeywords={Laplace eigenfunctions, critical points, critical sets, higher-order zeros}
}

\newtheorem{theorem}{Theorem}[section]
\newtheorem{proposition}[theorem]{Proposition}
\newtheorem{lemma}[theorem]{Lemma}
\numberwithin{equation}{section}

\renewcommand{\Re}{\operatorname{Re}}
\renewcommand{\Im}{\operatorname{Im}}
\DeclareMathOperator{\Crit}{Crit}
\DeclareMathOperator{\diver}{div}
\newcommand{\dd}{\mathrm{d}}
\newcommand{\tavg}[1]{\langle #1\rangle}
\DeclareMathOperator{\tr}{tr}
\DeclareMathOperator{\supp}{supp}
\newcommand{\T}{\mathbb T}
\DeclareMathOperator{\Sing}{Sing}
\DeclareMathOperator{\ord}{ord}
\DeclareMathOperator{\dist}{dist}
\newcommand{\av}[2]{\tavg{#1}_{#2}}

\ifdefined\AddToHook
  \newcommand{\statementpenalties}{\interlinepenalty=8800\postdisplaypenalty=8000\relax}
  \AddToHook{env/lemma/begin}{\statementpenalties}
  \AddToHook{env/proposition/begin}{\statementpenalties}
  \AddToHook{env/theorem/begin}{\statementpenalties}
\fi
\makeatletter
\def\@textbottom{\vskip\z@ \@plus 12pt\relax}
\let\@texttop\relax
\makeatother

\title[Critical points and higher-order zeros on closed surfaces]{Critical Points and Higher-Order Zeros of\\
Eigenfunctions on Closed Surfaces}
\author{Guiyu Xie}
\address{Qiuzhen College, Tsinghua University, Beijing 100084, P.R. China}
\email{xiegy25@mails.tsinghua.edu.cn}
\author{Shing-Tung Yau}
\address{Yau Mathematical Sciences Center, Tsinghua University, Beijing 100084, P.R. China}
\email{styau@tsinghua.edu.cn}

\author{Cheng Zhang}
\address{Yau Mathematical Sciences Center, Tsinghua University, Beijing 100084, P.R. China}
\email{czhang98@tsinghua.edu.cn}


\begin{document}

\begin{abstract}
We prove sharp bounds for real Laplace eigenfunctions of frequency $\lambda$ on a smooth closed connected surface $(M,g)$.
The number of critical points is at least a fixed positive multiple of $\lambda$ unless $(M,g)$ is a nonflat torus with infinite isometry group.
By choosing the torus metric, we realize any prescribed growth rate for this number up to constant factors along a sequence of eigenfunctions.
We bound the length of the critical set and the number of zeros of order at least $k\ge2$ by constant multiples of $\lambda$ and $\lambda^2/k^2$, respectively.
Both upper bounds extend to Schr\"odinger eigenfunctions with suitable potentials.
\end{abstract}
\maketitle

\section{Introduction}

Let $(M,g)$ be a smooth closed connected Riemannian surface with distance $d_g$, area measure $\dd V_g$ and Gauss curvature $K_g$. Let $\nabla_g$, $\diver_g$ and $\Delta_g=\diver_g\nabla_g$ denote the gradient, divergence and Laplacian.
For a real potential $V$ on $M$, let $u$ be a real-valued Schr\"odinger eigenfunction of frequency $\lambda$, so that
\begin{equation}\label{eq:schrodinger}
 -\Delta_g u+Vu=\lambda^2u,\qquad \lambda\ge1.
\end{equation}

\subsection{The number of critical points}\label{sec:number}
 For $u\in C^1(M)$ let
\begin{equation}\label{eq:critical}
 \Crit(u)=\{x\in M:\nabla_g u(x)=0\},\qquad N=\#\Crit(u).
\end{equation}
Thus $N$ counts distinct critical points and may be infinite.

Our first two results concern Laplace eigenfunctions, corresponding to $V=0$ in \eqref{eq:schrodinger}.
In 1982, Yau \cite[Problem~76]{Yau} asked how $N$ grows with the eigenvalue. He later conjectured that $N\to\infty$ for generic metrics \cite[p.~295]{Yau06}.
On a smooth torus with a circle of isometries, Jakobson and Nadirashvili \cite{JN} constructed a sequence of eigenfunctions with $\lambda\to\infty$ and $N$ bounded. Gu and Yau \cite[Theorems~1.1 and~1.3]{GY} showed that among closed connected orientable surfaces only tori with a nonzero Killing field can admit such a sequence.

Let $\chi(M)$ denote the Euler characteristic and $\operatorname{Isom}(M,g)$ the isometry group of $(M,g)$.

\begin{theorem}\label{main-thm}
Suppose that one of the following conditions holds.
\begin{enumerate}
\renewcommand{\labelenumi}{(\roman{enumi})}
\item $\chi(M)\ne0$.
\item $M$ is a torus and either $g$ is flat or $\operatorname{Isom}(M,g)$ is finite.
\item $M$ is a Klein bottle.
\end{enumerate}
Then every Laplace eigenfunction $u$ of frequency $\lambda\ge1$ satisfies
\begin{equation}\label{main-bound}
 \#\Crit(u)\ge c_g\lambda .
\end{equation}
\end{theorem}

Theorem~\ref{main-thm} shows that the torus is the only closed
connected surface on which the linear lower bound
\eqref{main-bound} can fail. Gu and Yau \cite[Theorem~1.3]{GY}
proved that $N\to\infty$ on orientable surfaces with $\chi(M)\ne0$.
We strengthen this conclusion to a sharp linear lower bound and
establish the same bound on every closed connected nonorientable
surface.

The isometry group is a compact Lie group whose Lie algebra consists of the Killing fields \cite[Ch.~8]{Petersen}. Thus it is finite exactly when $g$ has no nonzero Killing field.
On tori with finite isometry group, \eqref{main-bound} strengthens the conclusion $N\to\infty$ of Gu and Yau \cite[Theorem~1.1]{GY}. The bound also holds on flat tori despite their translation symmetry. By Ebin's theorem \cite[Corollary~8.2 and Proposition~8.3]{Ebin}, \eqref{main-bound} holds on a $C^\infty$-open dense set of torus metrics.

For Schr\"odinger eigenfunctions, even the conclusion $N\to\infty$ can fail. In Section~\ref{sec:sharpness} we construct a fixed real-analytic potential $V$ on a flat torus for which \eqref{eq:schrodinger} admits a sequence of eigenfunctions with $\lambda\to\infty$ and $N=4$.

On a smooth torus, Buhovsky, Logunov and Sodin \cite[Theorem~1]{BLS} constructed a sequence of Laplace eigenfunctions with $\lambda\to\infty$, each with infinitely many isolated critical points. Our next result prescribes the growth of finite counts up to constant factors. Let $\T=\mathbb R/(2\pi\mathbb Z)$ and $\T^2=\T\times\T$.

\begin{theorem}\label{prescribed}
For every $F:[1,\infty)\to[1,\infty)$ there is a smooth metric on $\T^2$ and a sequence of Laplace eigenfunctions $u_j$ for this metric with frequencies $\lambda_j\to\infty$ such that
\[
 \#\Crit(u_j)\approx F(\lambda_j).
\]
\end{theorem}

No regularity or monotonicity of $F$ is required. If $F(t)=o(t)$, then $\#\Crit(u_j)/\lambda_j\to0$, so \eqref{main-bound} fails for the metric in Theorem~\ref{prescribed}.

\subsection{The length of the critical set}
Let $\mathcal H_g^1$ denote one-dimensional Hausdorff measure normalized to agree with arclength.

When $V=0$, $\Crit(u)\times\{0\}$ lies in the critical set of the harmonic lift $(x,t)\mapsto u(x)\cosh(\lambda t)$ on $M\times\mathbb R$. Thus $\Crit(u)$ has finite length by \cite[Theorem~1.1]{HON} and \cite[Theorem~1.1]{Hardt}. An exponential upper bound $\exp(C_g\lambda^2)$ follows by applying the critical set estimate of Naber and Valtorta \cite[Remark~1.2]{NV} to this lift and using the doubling inequality of Donnelly and Fefferman \cite[Theorem~4.2(ii)]{DF}.

For real-analytic metrics, Bakri \cite[Theorem~1.2]{Bakri} obtained a linear bound by gradient doubling and analytic continuation. Zhu \cite[Theorem~4]{ZhuD} proved the same bound for Dirichlet eigenfunctions on compact real-analytic surfaces with boundary.

We say that $V\in C^\infty(M)$ satisfies the \emph{finite-order condition} if $V-V(x)$ vanishes to finite order at each $x\in M$.

\begin{theorem}\label{thm:length}
Let $V\in C^\infty(M)$ be constant or satisfy the finite-order condition. Then every nonconstant eigenfunction $u$ in \eqref{eq:schrodinger} satisfies
\begin{equation}\label{eq:length}
 \mathcal H_g^1(\Crit(u))\le C_{g,V}\lambda .
\end{equation}
\end{theorem}

For $V=0$, Theorem~\ref{thm:length} extends Bakri's bound to smooth metrics. For any smooth $V$, \eqref{eq:length} holds when $\lambda^2\ge 2\|V\|_\infty$. The finite-order condition cannot be omitted in general, as the last example in Section~\ref{sec:sharpness} shows.

\subsection{Higher-order zeros}
We assume only that $V$ belongs to the Kato class, i.e.,
\begin{equation}\label{eq:kato}
 \lim_{r\downarrow0}\sup_{x\in M}
 \int_{d_g(x,y)<r}\log\frac{1}{d_g(x,y)}\,|V(y)|\,\dd V_g(y)=0 .
\end{equation}
See Simon \cite[pp.~453--455]{Simon} and Blair, Sire and Sogge \cite[Definition~1.2 and \S2.1]{BSS}.
On a closed surface the Kato class contains $L^p(M)$ for every $p>1$ and allows for critically singular potentials.
For $V$ in this class, the form sum $-\Delta_g+V$ is self-adjoint and bounded below, with continuous eigenfunctions.
Let $B_g(z,r)$ denote the geodesic ball of radius $r$ centered at $z$. For a zero $z$ of $u$ and an integer $k\ge2$ let
\begin{equation}\label{eq:singular}
 \begin{aligned}
 \ord_z u&=\sup\big\{s\ge0:\sup_{B_g(z,r)}|u|=O_z(r^s)\text{ as }r\downarrow0\big\},\\
 Z_k&=\{z\in M:u(z)=0,\ \ord_z u\ge k\}.
 \end{aligned}
\end{equation}
For smooth $u$, $\ord_z u$ is the degree of the first nonzero Taylor term when it exists.
We count each zero once. Let $\Sing(u)=Z_2$ denote the singular set of $u$. For smooth $u$,
\[
 \Sing(u)=\Crit(u)\cap\{u=0\}.
\]

For $V=0$, Cheng \cite[Theorem~2.5]{Cheng} proved that $\Sing(u)$ is finite. Nadirashvili's inequality \cite[p.~230, (8)]{Nad}, Courant's nodal domain theorem and Weyl's law give $\#Z_k\le C_g\lambda^2/k$. For related estimates, see \cite{Dong,DFS,Hezari,HT,Jung,Kok,Savo}.

\begin{theorem}\label{thm:count}
Let $V$ belong to the Kato class. Every eigenfunction $u$ in \eqref{eq:schrodinger} satisfies
\begin{equation}\label{eq:count}
 \#Z_k\le C_{g,V}\,\lambda^2/k^2
 \qquad\text{for every integer }k\ge2 .
\end{equation}
\end{theorem}

Theorem~\ref{thm:count} improves the dependence on $k$ from $k^{-1}$ to $k^{-2}$.

\subsection{Sharpness examples}\label{sec:sharpness}
On the unit sphere, let $x_1,x_2$ be the first two Cartesian coordinates and let $r,\theta$ denote colatitude and longitude. For an integer $m\ge2$ let
\[
 Y_m=\Re\big((x_1+ix_2)^m\big)=\sin^m r\cos(m\theta),\qquad
 \lambda_m^2=m(m+1).
\]
The critical points of this spherical harmonic are the two poles and the equatorial points with $m\theta\in\pi\mathbb Z$. Each pole is a zero of order $m$, and $\partial_\theta Y_m\ne0$ at every other zero. Hence
\[
 \#\Crit(Y_m)=2m+2\approx\lambda_m,\qquad \#Z_m=2.
\]
This proves sharpness in Theorem~\ref{main-thm}(i). It also shows that the exponent of $k$ in \eqref{eq:count} cannot be increased, since $\lambda_m^2/m^{2+\varepsilon}\to0$ for every $\varepsilon>0$.

On the flat square torus $\T^2$ let $(x,y)$ be the standard coordinates. For integers $j\ge1$ let
\[
 w_j(x,y)=\cos(jx)\cos y,\qquad \lambda_j^2=j^2+1.
\]
The critical points satisfy either $\sin(jx)=\sin y=0$ or $\cos(jx)=\cos y=0$. Each set has $4j$ points, so $\#\Crit(w_j)=8j\approx\lambda_j$. For even $j$, $w_j$ is invariant under the free involution $(x,y)\mapsto(x+\pi,-y)$ and descends to the flat Klein bottle with $4j$ critical points. This proves sharpness in Theorem~\ref{main-thm}(ii) and (iii).

The same torus shows that the powers of $\lambda$ in \eqref{eq:length} and \eqref{eq:count} are optimal. The eigenfunction $\cos(jx)$ has frequency $j$ and $2j$ critical circles of length $2\pi$. The eigenfunction $\sin(jx)\sin(jy)$ has frequency $\sqrt2\,j$ and exactly $4j^2$ higher-order zeros. These are the crossings $(a\pi/j,b\pi/j)$ with $a,b\in\{0,\ldots,2j-1\}$, all of order two.

We now construct the real-analytic potential mentioned in Section~\ref{sec:number}. In Euclidean coordinates $(s,t)$ let $V$ depend only on $s$ and solve $V''=3(V^2-1)$ with $V(0)=V'(0)=0$. The first integral $(V')^2=2V(V^2-3)$ gives simple turning points at $-\sqrt3$ and $0$. Thus $V$ is periodic. Let $L$ be its least period. There are exactly two turning points modulo $L$. For $E>\sqrt3$ let
\begin{equation}\label{ex:phase}
 a=E+V/2,\qquad J=\sqrt{E^3-3E/4},\qquad
 \theta(s)=J\int_0^s\frac{\dd x}{a(x)} .
\end{equation}
By \eqref{ex:phase}, the equation for $V$ and its first integral,
\[
 a\theta'=J,\qquad (E-V)a^2+aa''/2-(a')^2/4=J^2 .
\]
Let $u(s,t)=\sqrt{a(s)}\cos(t-\theta(s))$. Then $u$ satisfies \eqref{eq:schrodinger} with $\lambda=\sqrt{E+1}$. The phase increment $\theta(L)$ varies continuously with $E$ and is asymptotic to $L\sqrt E$. Choose $E\to\infty$ with $\theta(L)\in2\pi\mathbb Z$. Thus $u$ is well defined on $(\mathbb R/L\mathbb Z)\times\T$. For each $s$, $u_t=0$ precisely at $t=\theta(s)$ and $t=\theta(s)+\pi$ modulo $2\pi$, where
\[
 u_s=\pm\frac{V'(s)}{4\sqrt{a(s)}},
\]
respectively. Since $V'$ has exactly two zeros modulo $L$, $u$ has exactly four critical points.

The length bound \eqref{eq:length} can fail at $\lambda=1$ for a smooth potential. On the flat square torus let $\varphi$ be a nonzero nonnegative smooth function supported in a small disk. Let
\[
 u=1+\varphi,\qquad V=1+\frac{\Delta u}{u}.
\]
Then $V$ is smooth and $u$ satisfies \eqref{eq:schrodinger} with $\lambda=1$. Since $u$ is not harmonic, $V\not\equiv1$. Outside the disk $V=1$ and $\nabla u=0$, so $\Crit(u)$ contains an open set and has infinite length.

\subsection{Organization}
Section~\ref{reduction} states Propositions~\ref{global} and~\ref{belt} on the holomorphic limit and the conserved flux.
Section~\ref{proof-main} uses them to prove Theorem~\ref{main-thm}, except on flat tori, where Section~\ref{sec:tori} gives a direct Fourier proof.
Sections~\ref{compact} and~\ref{turns} prove the two propositions.
Sections~\ref{sec:prescribed} and~\ref{sec:measure} prove Theorems~\ref{prescribed} and~\ref{thm:length}, respectively.
Section~\ref{sec:count} reduces Theorem~\ref{thm:count} to a local Laplacian estimate and a global gradient bound, proved in Sections~\ref{sec:local} and~\ref{sec:scale}.

\subsection*{Notation}
Let $c,C>0$ be constants independent of $\lambda$ that may
vary from line to line. Subscripts indicate dependence, with
$g$ referring to $(M,g)$.
Let $A\lesssim B$ mean $A\le CB$, $A\approx B$ mean
$A\lesssim B\lesssim A$, and $A\ll B$ mean $A\le cB$
for sufficiently small $c>0$.
Let $\nabla,\diver,\Delta$ denote the Euclidean gradient,
divergence and Laplacian.
Let $D_r(x)$ be the Euclidean disk of radius $r$ about $x$
and $D_r=D_r(0)$.
For real $F$ let $\operatorname{osc}_A F=\sup_A F-\inf_A F$.
Let $\dd\sigma$ denote $\dd V_g$ on $M$, Lebesgue measure
in the plane and arclength on circles.
For $0<\sigma(A)<\infty$~let
\[
 \av{F}{A}=\frac{1}{\sigma(A)}\int_A F\,\dd\sigma,\qquad
 \tavg{F}=\av{F}{M},\qquad |M|=\int_M\dd V_g.
\]
\subsection*{Acknowledgments}
The authors are partially supported by the National Key R\&D Program of China
(Grant No.~2024YFA1015300) and by NSFC Grants 12371097.
\section{Preliminaries and main propositions}\label{reduction}

We state two consequences of $N=o(\lambda)$, one for the gradient direction and the other for the flux on embedded cylinders.
In the proofs of Theorems~\ref{main-thm} and~\ref{prescribed} we take $V=0$ in \eqref{eq:schrodinger} and let $h=\lambda^{-1}$.

\subsection{The energy and the gradient direction}
By \eqref{eq:critical}, failure of \eqref{main-bound} for a fixed metric gives a sequence with
\begin{equation}\label{small}
 N<\infty,\qquad hN\longrightarrow0 .
\end{equation}
Since $N\ge2$, we have $h\to0$. If $M$ is nonorientable, passage to the orientation double cover doubles $N$ and $\chi(M)$ and leaves $h$ unchanged. Thus we may assume that $M$ is oriented.

Let $x=(x_1,x_2)$ be oriented isothermal coordinates \cite[p.~222]{Lee}, and let $\rho>0$ be the conformal factor in $g=\rho(x)|\dd x|^2$. Since $\Delta_g=\rho^{-1}\Delta$, \eqref{eq:schrodinger} becomes
\begin{equation}\label{pde}
 -h^2\Delta u=\rho u .
\end{equation}
Let
\begin{equation}\label{data}
 U=u/h,\qquad p=\nabla u,\qquad
 E=U^2+|\nabla_g u|_g^2=U^2+|p|^2/\rho .
\end{equation}
For $\rho=1$ and a unit vector $\xi\in\mathbb R^2$, the plane wave $U=\cos(\xi\cdot x/h)$ has $E=1$, and $p$ stays parallel to $\xi$ as it changes sign. To record the line independently of sign, identify $p$ with $p_1+ip_2$. Let $z=x_1+ix_2$ and
\begin{equation}\label{complex}
 D_\pm=\partial_1\pm i\partial_2,\qquad
 p=D_+u,\qquad m=\frac p{\bar p}\quad(p\ne0).
\end{equation}
Thus $D_+/2$ is the Cauchy--Riemann operator. Off $\Crit(u)$ let $\phi$ be a local argument of $p$, so $m=e^{2i\phi}$. On $\Crit(u)$ let $m=1$.

To control variations of $E$, let $v=\log E$ with $\log0=-\infty$. Off $\Crit(u)$ let
\begin{equation}\label{angle}
 b=\frac{\rho E}{|p|^2}\ge1,\qquad
 q=b|\nabla v|^2=\frac{\rho|\nabla E|^2}{E|p|^2}.
\end{equation}
Let $J$ denote counterclockwise rotation by $\pi/2$ and $\nabla^2u$ the Euclidean Hessian. By \eqref{pde}--\eqref{complex},
\[
 |p|^2\nabla\phi=(\nabla^2u)Jp,\qquad
 \rho\nabla E=2\big(\nabla^2u-(\Delta u)\mathrm{Id}\big)p-|p|^2\nabla\log\rho .
\]
Since $JAJ=A-(\tr A)\mathrm{Id}$ for symmetric $2\times2$ matrices $A$, \eqref{angle} gives
\begin{equation}\label{cyl:angle}
 b\nabla v=2J\nabla\phi-\nabla\log\rho,\qquad
 \diver(b\nabla v)=-\Delta\log\rho .
\end{equation}
Here $\nabla\phi$ is independent of the choice of argument.

Let $q=0$ on $\Crit(u)$. By \eqref{data} and \eqref{angle}, $q\,\dd x=b|\nabla_g v|_g^2\,\dd V_g$ off $\Crit(u)$, so the measure is intrinsic. For $N<\infty$ and piecewise continuous $H:\mathbb R\to[0,\infty)$, Gu and Yau \cite[Proposition~2.3]{GY} give
\begin{equation}\label{gyq}
 \int_M H(v)q\,\dd x\lesssim_g N\int_{\mathbb R}H(t)\,\dd t ,
\end{equation}
where the integrand is set to zero on $\Crit(u)$. Taking $H=\mathbf1_I$ for a bounded interval $I$ gives
\begin{equation}\label{band}
 \int_{\{v\in I\}}|\nabla v|^2\,\dd x\le\int_{\{v\in I\}}q\,\dd x\lesssim_g |I|N .
\end{equation}

\subsection{The holomorphic limit}
For bounded $N$, Gu and Yau \cite[Propositions~4.1 and~4.3]{GY} normalize $v$ to have mean zero and obtain subsequential limits $v_\infty,m_\infty$. On the regular set their equations \cite[(5.1) and Proposition~5.1]{GY} imply
\[
 D_+\bigg(\frac{m_\infty}{\rho e^{2v_\infty}}\bigg)=0 .
\]
Under \eqref{small}, $N$ may grow and \eqref{band} gives no fixed bound on $\nabla v$ even on a single interval of values. We therefore form the quotient before taking a limit. Let
\begin{equation}\label{direction}
 f_h=\frac{m}{\rho E^2}\quad(E>0),\qquad f_h=0\quad(E=0).
\end{equation}
Under a holomorphic change $w=w(z)$, $E$ is invariant. Let the superscripts $(z),(w)$ indicate the respective coordinates and let $w'=\dd w/\dd z$. By \eqref{complex} and \eqref{direction}, almost everywhere
\begin{equation}\label{trans}
 p^{(w)}=\frac{p^{(z)}}{\overline{w'}},\qquad
 \rho^{(w)}=\frac{\rho^{(z)}}{|w'|^2},\qquad
 f_h^{(w)}=(w')^2 f_h^{(z)} .
\end{equation}

\begin{proposition}\label{global}
Under \eqref{small}, after rescaling $u$ and passing to a subsequence, $f_h$ converges locally in measure to a holomorphic coefficient $f\not\equiv0$. Let $\alpha=\rho|f|$. Then
\begin{equation}\label{direction-id}
 |f|D_+\alpha=fD_-\alpha\qquad\text{wherever }f\ne0.
\end{equation}
\end{proposition}

By \eqref{trans}, $f^{(w)}=(w')^2f^{(z)}$, so $\alpha$ is globally defined. Since $f$ has isolated zeros, \eqref{direction} gives locally in measure
\begin{equation}\label{alpha}
 E^{-2}=\rho|f_h|\longrightarrow\alpha,\qquad m\longrightarrow f/|f|,
\end{equation}
with quotients defined almost everywhere. To make the limiting line horizontal where $f\ne0$, choose a local branch of $\sqrt{f^{(z)}}$ away from the zeros and let $w=s+i\theta$ be a primitive of $1/\sqrt{f^{(z)}}$ \cite[Ch.~4]{Ahlfors}. By \eqref{trans}, $f^{(w)}=1$ and $\rho^{(w)}=\alpha$. Thus \eqref{direction-id} gives $\partial_\theta\alpha=0$. Dropping superscripts, we obtain
\begin{equation}\label{atlas}
 f=1,\qquad g=\rho(s)(\dd s^2+\dd\theta^2),\qquad \rho(s)=\alpha .
\end{equation}
By \eqref{alpha}, locally in measure in these coordinates,
\begin{equation}\label{rec}
 E\longrightarrow\rho(s)^{-1/2},\qquad m\longrightarrow1.
\end{equation}

\subsection{The conserved flux}
Let $I_0$ be an open interval and $\T_L=\mathbb R/L\mathbb Z$ for $L>0$. If $I_0\times\T_L$ embeds in $M$ with metric \eqref{atlas}, let
\begin{equation}\label{period}
 P_u(s)=\int_0^L u_su_\theta\,\dd\theta .
\end{equation}
Since $\rho$ is independent of $\theta$, \eqref{pde} and \eqref{data} give
\[
 P'_u(s)=\tfrac12\int_0^L\partial_\theta
 (u_s^2-u_\theta^2-\rho U^2)\,\dd\theta=0 .
\]
Thus the flux is constant. We say that $u$ satisfies the \emph{vanishing flux condition} if
\begin{equation}\label{vanishing-flux}
 P_u(s)=0\qquad\text{for some (equivalently, every) }s\in I_0 .
\end{equation}

\begin{proposition}\label{belt}
On a fixed embedded cylinder with metric \eqref{atlas}, \eqref{small} and \eqref{rec} imply $P_u\ne0$ for all sufficiently small $h$.
\end{proposition}

\section{Proof of Theorem~\ref{main-thm}}\label{proof-main}

We use Proposition~\ref{belt} to show that the holomorphic limit defines a flat metric on the entire surface.
Except on flat tori, assume \eqref{small} and pass to the orientation double cover if necessary, retaining the notation $M,g,u,N$. Let $f,\alpha$ be as in Proposition~\ref{global}.

\subsection{Surfaces of nonzero Euler characteristic}
Where $\alpha>0$, \eqref{atlas} makes $g/\alpha$ flat. To apply Gauss--Bonnet on $M$, we show that a zero of $f$ would give a cylinder with vanishing flux.

In an isothermal coordinate $z$ centered at a zero, let $f=z^k b(z)$ with $k\ge1$ and $b$ holomorphic, $b(0)\ne0$. Since $\alpha=|z|^k\rho|b|$, \eqref{direction-id} gives, for small $z\ne0$,
\[
 \frac{z^k b(z)}{|z|^k|b(z)|}
 =\frac{D_+\log\alpha}{D_-\log\alpha}
 =\frac{k/\bar z+O(1)}{k/z+O(1)} .
\]
For $z=re^{i\vartheta}$, letting $r\downarrow0$ gives $e^{ik\vartheta}b(0)/|b(0)|=e^{2i\vartheta}$ for all $\vartheta$. Thus $k=2$ and $b(0)=a^2$ for some $a>0$. Choose $\sqrt f=az+O(z^2)$. The form $\dd z/\sqrt f$ has a simple pole of residue $1/a$. Let $G$ be a holomorphic primitive of $1/\sqrt f-1/(az)$ across $0$ \cite[Ch.~4]{Ahlfors}. Let
\[
 \zeta=z e^{aG(z)},\qquad w=s+i\theta=a^{-1}\log\zeta,\qquad
 \dd w=\frac{\dd z}{\sqrt f} .
\]
Since $\zeta'(0)\ne0$, the punctured disk $0<|\zeta|<\delta$ for small $\delta$ is an embedded cylinder as in \eqref{atlas} with $s<a^{-1}\log\delta$ and period $2\pi/a$. For each $u$, conformal invariance of the Dirichlet integral and \eqref{period} give
\[
 2\int_{-\infty}^{a^{-1}\log\delta}|P_u(s)|\,\dd s
 \le\int_{0<|\zeta|<\delta}(u_s^2+u_\theta^2)\,\dd s\,\dd\theta
 \le\int_M|\nabla_g u|_g^2\,\dd V_g<\infty .
\]
Thus the constant $P_u$ vanishes, contradicting Proposition~\ref{belt} on any fixed bounded subcylinder by \eqref{rec}.

Let $g_0=g/\alpha$. Since $\alpha>0$ everywhere, $g_0$ is smooth and flat on $M$ by \eqref{atlas}. Gauss--Bonnet \cite[\S4-5]{Carmo} gives $\chi(M)=0$, proving (i).

\subsection{Tori}\label{sec:tori}
Suppose first that $M$ is a torus with finite isometry group or the orientation double cover of a Klein bottle. Lift $g_0$ to its Euclidean universal cover \cite[Ch.~12]{Lee}. The deck group consists of translations since every other orientation-preserving Euclidean isometry has a fixed point. Compactness makes it a lattice $\Gamma$. In these coordinates $g=\alpha g_0$, hence $|f|=1$. Thus $f$ is constant by holomorphicity. After rotation, \eqref{trans} and \eqref{direction-id} give
\begin{equation}\label{cover}
 M=\mathbb C/\Gamma,\qquad w=s+i\theta,\qquad f^{(w)}=1,\qquad
 g=\alpha(s)(\dd s^2+\dd\theta^2).
\end{equation}
Translations in $\theta$ descend to a nontrivial one-parameter group of isometries of $g$. This proves (ii) when $\operatorname{Isom}(M,g)$ is finite.

For a flat torus let $\Lambda\subset\mathbb R^2$ be a lattice with $M=\mathbb R^2/\Lambda$. We prove \eqref{main-bound} directly. Assume $N<\infty$ and normalize $\tavg{U^2}=1$. By \eqref{pde} and \eqref{data},
\begin{equation}\label{flat:basic}
 p=h\nabla U,\qquad E=U^2+|p|^2,\qquad \tavg{|p|^2}=1 .
\end{equation}
For a plane wave $E$ is constant and some directional derivative vanishes. To find the smallest $L^2$ norm of a directional derivative, let $p\otimes p=(p_i p_j)_{i,j=1}^2$ and diagonalize $\tavg{p\otimes p}$ by rotation. Choose the second axis for the smaller eigenvalue and let $\sigma\ge0$ be its square root. If $\sigma=0$, the line through a maximum parallel to the second axis consists of maxima, contrary to $N<\infty$. Let $a_1=p_1$ and $a_2=p_2/\sigma$. By \eqref{flat:basic},
\begin{equation}\label{flat:data}
 0<\sigma\le1/\sqrt2,\qquad
 \tavg{a_1^2}=1-\sigma^2,\quad \tavg{a_2^2}=1,\quad \tavg{a_1a_2}=0 .
\end{equation}
For the Fourier expansion write $k=(k_1,k_2)$ and let
\begin{equation}\label{flat:lattice}
 \Lambda^*=\{k\in\mathbb R^2:k\cdot\Lambda\subset2\pi\mathbb Z\},\qquad
 \mathcal F_\lambda=\{k\in\Lambda^*:|k|=\lambda\},\qquad
 c_k=\tavg{U e^{-ik\cdot x}}.
\end{equation}
Summing over $\mathcal F_\lambda$ in \eqref{flat:lattice}, we obtain from \eqref{pde} and \eqref{flat:basic}
\begin{equation}\label{flat:series}
 U=\sum_k c_ke^{ik\cdot x},\qquad
 E=\sum_{k,\ell}(1-h^2k\cdot\ell)c_kc_\ell e^{i(k+\ell)\cdot x}.
\end{equation}
Let $r_k=|c_k|^2$. Since $U$ is real, $r_{-k}=r_k$. By \eqref{flat:basic}--\eqref{flat:series} and Parseval's identity \cite[Ch.~VII]{SW},
\begin{equation}\label{flat:sums}
 \sum_k r_k=1,\qquad \sum_k k_2 k r_k=(0,\lambda^2\sigma^2).
\end{equation}

\begin{lemma}\label{flat:lower}
$\lambda^2\sigma\lesssim_g N\operatorname{osc}_M(E^2)$.
\end{lemma}
\begin{proof}
To recover the second moment in \eqref{flat:sums}, pair $\partial_2 E$ with $\partial_2(U^2)$. A nonzero sum $k+\ell$ determines $\{k,\ell\}$ by intersecting the circles of radius $\lambda$ centered at $0$ and $k+\ell$. The diagonal terms vanish in $E$. Counting both orders and using \eqref{flat:basic}--\eqref{flat:sums} and $r_{-k}=r_k$, we obtain
\begin{equation}\label{flat:pairing}
\begin{aligned}
 \lambda\sigma\tavg{(\partial_2 E)Ua_2}
 &=\tfrac12\tavg{(\partial_2 E)\partial_2(U^2)}\\
 &=\sum_{k,\ell}(k_2+\ell_2)^2(1-h^2k\cdot\ell)r_kr_\ell\\
 &=2\sum_k k_2^2r_k-2h^2\Big|\sum_k k_2 k r_k\Big|^2\\
 &=2\lambda^2\sigma^2(1-\sigma^2)\ge\lambda^2\sigma^2 .
\end{aligned}
\end{equation}
The same count gives $\tavg{F^4}\le3\tavg{F^2}^2$ for every real eigenfunction $F$ of frequency $\lambda$. Indeed, in Parseval's formula for $F^2$ the zero mode contributes $\tavg{F^2}^2$ and each nonzero mode has at most two summands.

To apply this estimate to both components in \eqref{flat:data}, let $Q=a_1^2+a_2^2$. In the averages below let quotients with denominator $Q$ or $|p|^2$ be zero on $\Crit(u)$. Since $\tavg{Qa_2^2}\le6$, \eqref{flat:basic}, \eqref{flat:pairing} and Cauchy--Schwarz give
\begin{equation}\label{flat:cs}
 \lambda^2\sigma^2\le\tavg{(\partial_2 E)Ua_2}^2
 \le 6\bigg\langle\frac{E|\nabla E|^2}{Q}\bigg\rangle .
\end{equation}
We replace $Q$ by $|p|^2$ to use \eqref{gyq}. Off $\Crit(u)$ let
\[
 A=\arg\frac{a_1+ia_2}{a_1+i\sigma a_2}\in(-\pi/2,\pi/2).
\]
The quotient has positive real part. Differentiating the arguments and using \eqref{angle}--\eqref{cyl:angle} and \eqref{flat:data} with $\rho=1$ gives
\[
 \nabla A=\bigg(\frac{|p|^2}{\sigma Q}-1\bigg)\nabla\phi
 =-\tfrac12\bigg(\frac1{\sigma Q}-\frac1{|p|^2}\bigg)J\nabla E .
\]
Pair with the divergence-free field $J\nabla(E^2)$ and integrate. Boundary terms on shrinking circles about the finitely many critical points vanish since $A$ is bounded. The integrand is bounded since $Q\ge|p|^2$ and $|\nabla E|\lesssim_u|p|$ by \eqref{flat:basic}. Thus
\begin{equation}\label{flat:weighted}
 \bigg\langle\frac{E|\nabla E|^2}{Q}\bigg\rangle
 =\sigma\bigg\langle\frac{E|\nabla E|^2}{|p|^2}\bigg\rangle
 =\sigma\tavg{E^2q}
 \lesssim_g \sigma N\operatorname{osc}_M(E^2).
\end{equation}
Here we used \eqref{angle} and \eqref{gyq} with $H(t)=e^{2t}\mathbf1_{[\min_M E,\max_M E]}(e^t)$, whose integral is $\tfrac12\operatorname{osc}_M(E^2)$. Combine \eqref{flat:cs} and \eqref{flat:weighted} and divide by $\sigma$.
\end{proof}

\begin{lemma}\label{flat:upper}
$\operatorname{osc}_M(E^2)\lesssim_g\lambda\sigma$.
\end{lemma}
\begin{proof}
The moment in \eqref{flat:sums} controls frequencies in \eqref{flat:lattice} with large $|k_2|$. For the others we use the bound
\begin{equation}\label{flat:strip}
 \#\{k\in\mathcal F_\lambda:|k_2|\le r\}\lesssim_g (1+r)^{1/4}\qquad(r\ge0).
\end{equation}
Indeed, $(\lambda-|k_1|)^2+k_2^2\le2k_2^2$, so the points lie in two disks of radius $\sqrt2\,r$. In lattice coordinates translate each disk by an integer vector into $[-B,B]^2$ with $1\le B\lesssim_g1+r$. The circle becomes an ellipse. If it contains five integer points, they determine it uniquely since no three are collinear. Its coefficients thus span the kernel of an integer matrix and may be taken integral. Both the homogenized form and its binary quadratic part are nonsingular. Now \cite[Lemma~13]{BHS} with first coordinate $1$ and exponent $1/4$ gives \eqref{flat:strip}.

Let $\delta=\tfrac14\min_{0\ne k\in\Lambda^*}|k|$. Each disk at $r=\delta$ contains at most one point. Hence the modes with $|k_2|<\delta$ form at most one antipodal pair and alone give constant energy by \eqref{flat:series}. To expand $E^2$, for each $\mathbf k=(k^1,\ldots,k^4)\in\mathcal F_\lambda^4$ let
\[
 T=\bigg(\sum_{j=1}^4((k^j)_2)^2\bigg)^{1/2},\qquad d_{\mathbf k}=\prod_{j=1}^4|c_{k^j}|.
\]
By \eqref{flat:strip} there are $O_g(1+r)$ quadruples with $T\le r$. Summing over $2^m\delta\le T<2^{m+1}\delta$, $m\ge0$, gives $\sum_{T\ge\delta}T^{-2}\lesssim_g1$. Since $|1-h^2k\cdot\ell|\le2$, \eqref{flat:series}--\eqref{flat:sums} give
\[
 \operatorname{osc}_M(E^2)\lesssim\sum_{T\ge\delta}d_{\mathbf k}
 \le\bigg(\sum_{T\ge\delta}T^{-2}\bigg)^{1/2}
       \bigg(\sum_{\mathbf k} T^2 d_{\mathbf k}^2\bigg)^{1/2}
 \lesssim_g\bigg(4\sum_k k_2^2 r_k\bigg)^{1/2}=2\lambda\sigma .\qedhere
\]
\end{proof}

By Lemmas~\ref{flat:lower} and~\ref{flat:upper},
\[
 \lambda^2\sigma\lesssim_g N\operatorname{osc}_M(E^2)\lesssim_g N\lambda\sigma .
\]
Canceling $\lambda\sigma>0$ proves \eqref{main-bound} and completes (ii).

\subsection{Klein bottles}
Return to \eqref{small} on the orientation double cover of a Klein bottle. Let $\iota$ be its deck involution. Since $\iota$ preserves $g,u$, it preserves $E$ by \eqref{data} and $\alpha$ by \eqref{alpha} and continuity. Thus it is an orientation-reversing isometry of $g/\alpha$ and lifts in \eqref{cover} to a map of the form
\begin{equation}\label{klein:lift}
 w\longmapsto a\bar w+b,\qquad a,b\in\mathbb C,\qquad |a|=1,\qquad a\bar\Gamma=\Gamma .
\end{equation}
By $u\circ\iota=u$, \eqref{complex} and \eqref{klein:lift}, $p\circ\iota=a\bar p$ and $m\circ\iota=a^2\bar m$ almost everywhere. Passing to the limit by \eqref{rec} gives $a^2=1$, even for constant $\alpha$.

By \eqref{klein:lift}, $\bar\Gamma=\Gamma$. Thus $2i\Im\gamma,2\Re\gamma\in\Gamma$ for every $\gamma\in\Gamma$. Since $\Gamma$ spans $\mathbb C$ over $\mathbb R$, both $\Gamma\cap i\mathbb R$ and $\Re\Gamma\subset\tfrac12(\Gamma\cap\mathbb R)$ are nonzero discrete groups. Let $\Gamma\cap i\mathbb R=iL\mathbb Z$ with $L>0$. Fix an interval of length less than the least positive element of $\Re\Gamma$. Its product with $\T_L$ embeds in $M$.

The flux \eqref{period} is constant on the entire $s$-axis. Since $\iota(s,\theta)=(as+\Re b,-a\theta+\Im b)$ modulo $\Gamma$, differentiating $u\circ\iota=u$ gives $(u_su_\theta)\circ\iota=-a^2u_su_\theta$. Integration over a period gives
\[
 P_u(s)=-a^2P_u(as+\Re b)=-P_u(s).
\]
Thus \eqref{vanishing-flux} holds on this fixed cylinder, contradicting Proposition~\ref{belt} by \eqref{rec} and \eqref{cover}. This proves (iii).\qed

\section{The holomorphic limit}\label{compact}

We prove Proposition~\ref{global} by deriving an approximate Cauchy--Riemann equation for a regularization of $f_h$ in \eqref{direction}.
To control $\nabla v$ by \eqref{band}, we first restrict $v=\log E$ to intervals of bounded length.

On a fixed interior disk of an oriented isothermal chart, let $F\simeq G$ mean that for some complex vector field $A=(A_1,A_2)$ and scalar $B$ we have in distributions
\begin{equation}\label{errors}
 F-G=\diver A+B,\qquad \|A\|_2\le Ch\sqrt N,\qquad \|B\|_1\le ChN ,
\end{equation}
with Euclidean norms. Call $k\in C^1$ a multiplier if $\|k\|_\infty\lesssim1$ and $\|\nabla k\|_2\lesssim\sqrt N$. Multiplication by $k$ preserves \eqref{errors} since $\|A\cdot\nabla k\|_1\lesssim hN$. By \eqref{band} this applies to cutoffs in $v$ of bounded $C^1$ norm supported on intervals of bounded length. At $E=0$ extend these cutoffs and their products with $D_\pm v$ by zero.

\subsection{A weak equation for the gradient direction}
\begin{lemma}\label{dirprop}
Let $\eta:\mathbb R\to\mathbb R$ be smooth with support in an interval of length at most $8$. Then
\begin{equation}\label{weak}
 D_-(\rho\eta(v)m)\simeq\rho(\eta'-2\eta)(v)D_+v
\end{equation}
with $C\lesssim_g\|\eta\|_{C^1}$ in \eqref{errors}.
\end{lemma}
\begin{proof}
We approximate the projection onto the gradient line by a tensor with controlled divergence. Identify vectors and covectors by $g$ and take divergence in the last slot. Let $\nabla_X$ denote covariant differentiation along $X$, $\nabla_g^2u$ the covariant Hessian and $\tr_g$ the metric trace. Let $S=\dd u\otimes\dd u-u\nabla_g^2u$. By \eqref{eq:schrodinger}, \eqref{data} and the Ricci identity \cite[\S9.2.1]{Petersen},
\begin{equation}\label{covstress}
 \tr_g S=E,\qquad \diver_g S=-K_g u\,\dd u .
\end{equation}
Off $\Crit(u)$ let $n=\nabla_g u/|\nabla_g u|_g$, $t=Jn$ and $q_g=q/\rho$. As in Gu and Yau \cite[Propositions~3.3--3.4]{GY},
\begin{equation}\label{projbound}
 |S/E-n\otimes n|_g\lesssim h\sqrt{q_g},\qquad
 |\nabla_g u|_g|\nabla_g t|_g\lesssim\sqrt{E q_g}.
\end{equation}
Indeed, let $H=\nabla_g^2u-(\Delta_g u)n\otimes n$ and let $\|\cdot\|_{\rm op}$ denote the operator norm for $g$. Then
\begin{equation}\label{proj:calc}
 S-E n\otimes n=-uH,\quad 2H\nabla_g u=\nabla_g E,\quad
 \|H\|_{\rm op}=|Hn|_g=\tfrac12\sqrt{E q_g}
\end{equation}
by \eqref{eq:schrodinger}, \eqref{data} and \eqref{angle}, since $H$ is symmetric and trace free in dimension two. Use $|u|\le h\sqrt E$ and $|\nabla_g u|_g\nabla_X t=-H(X,t)n$ for every vector field $X$.

To cancel the derivative along $n$ when localizing in $v$, let $\varphi$ be a primitive of $\eta$. Evaluate both functions and their derivatives at $v$ and let $t(v)=\dd v(t)$. By \eqref{covstress},
\[
 \diver_g\big(\eta S/E+(\varphi-\eta)g\big)
 =-K_g\eta u\,\dd u/E+(\eta'-\eta)\big((S/E-n\otimes n)\nabla_g v-t(v)t\big).
\]
To cancel $-t(v)$, let $Y=J\nabla_g v$ and $\Phi=h\arcsin(u/(h\sqrt E))$. Then $Y(v)=\diver_gY=0$ and $Y(\Phi)=Y(u)/|\nabla_g u|_g=-t(v)$ by \eqref{data}. Thus for
\begin{equation}\label{weighted-tensor}
 R_\varphi=\eta S/E+(\varphi-\eta)g-(\eta'-\eta)\Phi\,t\otimes Y
\end{equation}
the product rule gives
\begin{equation}\label{cylform}
 \diver_g R_\varphi=-K_g\eta u\,\dd u/E
 +(\eta'-\eta)\big((S/E-n\otimes n)\nabla_g v-\Phi\,\nabla_Y t\big).
\end{equation}
Since $|Y|_g=|\nabla_g u|_g\sqrt{q_g/E}$ by \eqref{angle} and $|\Phi|\le\pi h/2$, \eqref{projbound} and \eqref{weighted-tensor}--\eqref{cylform} give
\begin{equation}\label{cylerror}
 \begin{aligned}
 |R_\varphi-\eta n\otimes n-(\varphi-\eta)g|_g
 &\lesssim h(|\eta|+|\eta'-\eta|)\sqrt{q_g},\\
 |\diver_g R_\varphi|_g&\lesssim_g h(|\eta|+|\eta'-\eta|q_g).
 \end{aligned}
\end{equation}
For fixed $u$, \eqref{proj:calc} shows that $Y\to0$ and $q_g$ stays bounded at critical points with $E>0$. Near $E=0$, $R_\varphi$ is a constant multiple of $g$. Hence $R_\varphi$ extends continuously and \eqref{cylform} holds in distributions by excising shrinking disks around the finitely many critical points. This argument for \eqref{weighted-tensor}--\eqref{cylerror} applies to any smooth $\varphi$ constant for sufficiently negative $v$.

Write $2R_\varphi=T+D$, where
\[
 T=(2\varphi-\eta)g+\eta(2n\otimes n-g)
  =(2\varphi-\eta)g+\rho\eta
 \begin{pmatrix}\Re m&\Im m\\ \Im m&-\Re m\end{pmatrix}.
\]
By \eqref{complex}, \eqref{band} and \eqref{cylerror},
\[
 \|\diver_g R_\varphi\|_1\lesssim_g hN\|\eta\|_{C^1},\qquad
 \|D\|_2\lesssim_g h\sqrt N\|\eta\|_{C^1}.
\]
Since $\rho\diver_g D=\diver D+O_g(|D|)$ for any covariant two-tensor $D$, \eqref{errors} gives $\rho\diver_g T\simeq0$ componentwise. For the symmetric tensor $T$,
\[
 \rho(\diver_gT)_i=\sum_j\partial_j T_{ij}
 -\tfrac12(T_{11}+T_{22})\partial_i\log\rho .
\]
Combining the two components gives
\[
 \rho D_+(2\varphi-\eta)+D_-(\rho\eta m)\simeq0 ,
\]
which is \eqref{weak}.
\end{proof}

\subsection{An approximate Cauchy--Riemann equation}
Let $\delta_0$ be unit mass at zero and let $\mathcal C(z)=1/(2\pi z)$, so $D_+\mathcal C=\delta_0$ \cite[Theorem~4.3.10]{AIM}. For $F,H,A,B$ supported in a disk $D$, convolution on $\mathbb R^2$ gives
\begin{equation}\label{basic}
 D_+F=D_-H+\diver A+B
 \quad\Longrightarrow\quad
 F=(D_-\mathcal C)*H+\sum_j(\partial_j\mathcal C)*A_j+\mathcal C*B .
\end{equation}
Let $TH=(D_-\mathcal C)*H$. Since $D_+\mathcal C=\delta_0$, the Fourier multiplier of $T$ is
\[
 \frac{i\xi_1+\xi_2}{i\xi_1-\xi_2}
 =\frac{\xi_1-i\xi_2}{\xi_1+i\xi_2}
 \qquad(\xi\ne0).
\]
Since $|i\xi_1\pm\xi_2|=|\xi|$, Plancherel's theorem \cite[Ch.~I]{SW} bounds the $L^2$ norm of the sum of the first two terms in \eqref{basic} by $\|H\|_2+\|A\|_2$. The multiplier of $T$ is smooth away from zero and homogeneous of degree zero. Thus the Mihlin multiplier theorem \cite[Ch.~VI, \S4.4, Proposition~2(b), and Ch.~I, Theorem~3]{Stein} gives
\[
 \|TH\|_{4/3}\lesssim\|H\|_{4/3}.
\]
On $D$, convolution with $\mathcal C$ maps $L^{4/3}$ to $L^2$ and is compact on $L^1$. Let $D-D=\{x-y:x,y\in D\}$. Approximate $\mathcal C$ in $L^{4/3}(D-D)$ by smooth kernels and apply Young's inequality and Arzel\`a--Ascoli \cite[Theorem~4.25 and Exercise~4.30]{Brezis}.

On intervals where $\eta(v)=e^{2v}$, the factor $\eta'-2\eta$ in \eqref{weak} vanishes. By \eqref{direction}, $f_h=1/(\rho E^2\bar m)$ a.e. We smooth its denominator before differentiating. The next identity isolates the error when $E^{-2}$ is replaced by a weight $a$.

\begin{lemma}\label{remove}
For $l\in\mathbb R$ let $a\in C_c^\infty((l-1,l+1))$ be real and $\sigma=a'+2a$. With both weights evaluated at $v$,
\begin{equation}\label{almost}
 D_+\bigg(\frac{(6a-\sigma)m}{\rho}\bigg)
 \simeq-\rho^{-3}D_-(\rho^2\sigma m^2)
\end{equation}
with $C\lesssim_g\|a\|_{C^2}$ in \eqref{errors}.
\end{lemma}
\begin{proof}
By homogeneity assume $\|a\|_{C^2}\le1$. Let $t=v-l$ and $P=\rho e^{2t}$. Let $\zeta$ be smooth, supported in a larger disk and equal to one near our disk, and let $\chi\in C_c^\infty((-3,3))$ equal one on $[-2,2]$. Extend $F=\zeta\chi(t)Pm$ by zero. Using \eqref{weak} in Lemma~\ref{dirprop} with weight $\chi(t)e^{2t}$ and applying \eqref{band} gives
\begin{equation}\label{reg:cutoff}
 \begin{aligned}
 D_-F&=\diver A+L+B,\qquad
 \|A\|_2+h\|L\|_2\lesssim_g h\sqrt N,\quad \|B\|_1\lesssim_g hN,\\
 L&=\chi(t)PmD_-\zeta+\zeta P\chi'(t)D_+v .
 \end{aligned}
\end{equation}
In particular $L=0$ on our disk for $|t|<2$.

Let $\eta$ be a smooth radial mollifier in the unit disk, $\eta_h=h^{-2}\eta(\cdot/h)$ and $Z=\eta_h*F$. To control both $F-Z$ and $D_-Z$, use $D_-\overline{\mathcal C}=\delta_0$ to write
\[
 X=(F-Z,hD_-Z)=(\overline{\mathcal C}-\eta_h*\overline{\mathcal C},h\eta_h)*D_-F .
\]
The first kernel vanishes for $|z|>h$ by the mean value property \cite[\S2.2.2]{Evans}. Both kernels have $L^1$ norm $O(h)$ by scaling. Convolution with their derivatives is bounded on $L^2$ by Plancherel and $h\|\nabla\eta_h\|_1=O(1)$. Thus in \eqref{reg:cutoff}, $\diver A+L$ contributes $O(h\sqrt N)$ in $L^2$ and $B$ contributes $O(h^2N)$ in $L^1$. Pairing with $X$ and using $\|X\|_\infty\lesssim_g1$ gives $\|X\|_2^2\lesssim_g h\sqrt N\|X\|_2+h^2N$. Since $\|\nabla Z\|_2=\|D_-Z\|_2$ on $\mathbb R^2$, we obtain on our disk
\begin{equation}\label{kernelbound}
 \|Z\|_\infty\lesssim_g1,\qquad
 \|Z-Pm\|_{L^2(\{|t|<2\})}+h\|\nabla Z\|_2\lesssim_g h\sqrt N .
\end{equation}

To approximate $1/\bar Z$ without dividing by $Z$, let $Y=Z/P^2$ on $|t|<2$. Since $|m|=1$, \eqref{band} and \eqref{kernelbound} give on this band
\[
 \|Y\|_\infty\lesssim_g1,\qquad \|\nabla Y\|_2\lesssim_g\sqrt N,\qquad
 \|\bar ZY-1\|_2\lesssim_g h\sqrt N .
\]
For any multiplier $k$ supported in $|t|<1$, $kY,kY^2,kZ$ are also multipliers by these bounds. We claim
\begin{equation}\label{reg:reciprocal}
 kD_-Z\simeq0,\qquad kD_+Y\simeq0 .
\end{equation}
The first follows from \eqref{kernelbound} and \eqref{reg:cutoff} since $kD_-Z\simeq kD_-F$ and $kL=0$. For the second, expand
\[
 kD_+Y=kY D_+(\bar ZY-1)-kY^2D_+\bar Z-k(\bar ZY-1)D_+Y .
\]
The middle term satisfies \eqref{errors} by the first identity with multiplier $\overline{kY^2}$. The other two satisfy \eqref{errors} by the product rule and Cauchy--Schwarz.

To obtain the $m^2$ term of \eqref{almost}, apply \eqref{weak} with weight $\sigma e^{-2t}$ and use \eqref{kernelbound} to write
\[
 D_-(\sigma e^{-4t}Z)\simeq \rho e^{-2t}(\sigma'-4\sigma)D_+v .
\]
Multiply by $\rho^{-3}Z$, a multiplier by \eqref{kernelbound}. To cancel $\sigma'-4\sigma$, let $c=6a-\sigma$, so $c'+2c=4\sigma-\sigma'$. By \eqref{reg:reciprocal},
\[
 \begin{aligned}
 \rho^{-3}D_-(\sigma e^{-4t}Z^2)&\simeq (\sigma'-4\sigma)e^{2t}Y D_+v,\\
 D_+(ce^{2t}Y)&\simeq(c'+2c)e^{2t}Y D_+v .
 \end{aligned}
\]
The right sides cancel. On $|t|<1$, $P=\rho e^{2t}$ and \eqref{kernelbound} give
\[
 \|e^{2t}Y-m/\rho\|_2+\|e^{-4t}Z^2-\rho^2m^2\|_2\lesssim_g h\sqrt N .
\]
After multiplication by $c$ and $\sigma$, respectively, the derivatives of these differences have the form \eqref{errors}. This gives \eqref{almost}.
\end{proof}

\subsection{Proof of Proposition~\ref{global}}
We need a weight $a$ close to $E^{-2}$ with small $a'+2a$ in Lemma~\ref{remove}. For $0<r<1$, a cutoff at $E\approx r$ costs $O(r^{-2})$ in both the weight and the error constant in \eqref{errors}. To keep $r^{-4}hN=1$, let $r=(hN)^{1/4}<1$ by \eqref{small} and, with primes denoting differentiation in $v$, let
\begin{equation}\label{weights}
 \varphi=(E+r)^{-2},\qquad a=-\tfrac12\varphi'=\frac{E}{(E+r)^3},\qquad
 \sigma=a'+2a=\frac{3rE}{(E+r)^4}.
\end{equation}
Normalize $\tavg{\varphi}=1$. This is possible since $E>0$ a.e. and the integral decreases continuously from $r^{-2}|M|$ to zero as the scale of $u$ increases.

Let $(\chi_j)_{j\in\mathbb Z}$ be a smooth partition of unity on $\mathbb R$ by translates supported in $(j-1,j+1)$. Since $r^2 a$ and its first two derivatives decay exponentially in $|v-\log r|$, $\sum_j\|\chi_ja\|_{C^2}\lesssim r^{-2}$. Summing \eqref{weak} and \eqref{almost} for $\chi_j a$ gives both identities for $a$, with
\begin{equation}\label{reg:errors}
 \|A\|_2+\|B\|_1\lesssim_g r^{-2}hN=r^2 .
\end{equation}
Here \eqref{band} gives absolute convergence in $L^2$ of the terms containing $D_+v$.

To estimate $\varphi$ in $L^2$, let $G=a+\varphi$ and $H=am$. Since $G'=a'-2a$ and $0\le a\le\varphi$, \eqref{weak} gives
\begin{equation}\label{low:equation}
 \rho D_+G=D_-(\rho H)+\diver A+B,\qquad |H|\le G/2 .
\end{equation}
Let $D$ be an interior disk and $\zeta\in C_c^\infty(D)$. Multiply \eqref{low:equation} by $\zeta/\rho$ and extend by zero. By \eqref{reg:errors}, with new errors of the same size,
\[
 D_+(\zeta G)=D_-(\zeta H)+\diver A+B+L,\qquad
 L=G D_+\zeta+H(\zeta D_-\log\rho-D_-\zeta).
\]
Let $X=\|G\|_{L^2(M)}$. By interpolation, \eqref{weights}, \eqref{reg:errors} and $\tavg{\varphi}=1$,
\[
 \|L\|_{4/3}\lesssim_{g,\zeta}\|G\|_1^{1/2}X^{1/2}\lesssim_{g,\zeta} X^{1/2},
 \qquad
 \|B\|_1\|G\|_\infty\lesssim_{g,\zeta}r^2r^{-2}=1 .
\]
Pairing \eqref{basic} with $\zeta G$ and using \eqref{low:equation} gives
\[
 \begin{aligned}
 \|\zeta G\|_2^2&\le
 (\|\zeta H\|_2+\|A\|_2+C\|L\|_{4/3})\|\zeta G\|_2+C\|B\|_1\|\zeta G\|_\infty\\
 &\le\tfrac12\|\zeta G\|_2^2+C_{g,\zeta}(1+X^{3/2}).
 \end{aligned}
\]
Absorb the first term and sum over cutoffs equal to one on a finite cover. Thus $X^2\lesssim_g1+X^{3/2}$. Since $|\varphi-a|+|\sigma|\le4r\varphi^{3/2}$ by \eqref{weights},
\begin{equation}\label{reg:bound}
 \|\varphi\|_2\lesssim_g1,\qquad \|\varphi-a\|_{4/3}+\|\sigma\|_{4/3}\lesssim_g r .
\end{equation}

We now use \eqref{almost} to obtain compactness of $H/\rho$. Localizing gives
\begin{equation}\label{compacteq}
 D_+\bigg(\frac{\zeta H}{\rho}\bigg)
 =D_+\bigg(\frac{\zeta\sigma m}{6\rho}\bigg)
 -D_-\bigg(\frac{\zeta\sigma m^2}{6\rho}\bigg)+\diver A+B+L ,
\end{equation}
where \eqref{reg:errors} holds and $|L|\lesssim_{g,\zeta}\varphi$. Convolve \eqref{compacteq} with $\mathcal C$ as in \eqref{basic}. The first two terms give
\[
 \frac{\zeta\sigma m}{6\rho}-T\bigg(\frac{\zeta\sigma m^2}{6\rho}\bigg),
\]
which is $O(r)$ in $L^{4/3}$ by \eqref{reg:bound} and the $L^{4/3}$ bound for $T$. The divergence term gives $O(r^2)$ in $L^2$ and $\mathcal C*(B+L)$ is precompact in $L^1(D)$. Choose cutoffs equal to one on a finite cover and pass to a common subsequence. Then $H/\rho\to f$ locally in $L^1$.

Passing to the limit in \eqref{almost} using \eqref{reg:errors} and \eqref{reg:bound} gives $D_+f=0$ in distributions. Since $\Delta f=D_-D_+f=0$, Weyl's lemma \cite[Theorem~2.3.1, p.~42]{Morrey} gives a smooth representative of $f$, which is holomorphic by $D_+f=0$.

By \eqref{direction} and \eqref{weights},
\begin{equation}\label{reg:limit}
 H/\rho=(1-r\sqrt\varphi)^3 f_h\quad\text{a.e.},\qquad
 a=|H|\longrightarrow\alpha=\rho|f|\quad\text{locally in }L^1 .
\end{equation}
Since $r\sqrt\varphi\to0$ in measure, $f_h\to f$ locally in measure. Thus \eqref{trans} holds for $f$, and \eqref{reg:bound} and \eqref{reg:limit} give $\varphi\to\alpha$ in $L^1(M)$. In particular $\tavg{\alpha}=1$, so $f\not\equiv0$.

Finally $G=a+\varphi\to2\alpha$ in $L^1(M)$ by \eqref{reg:limit}. Passing to the limit in \eqref{low:equation} gives $2\rho D_+\alpha=D_-(\rho^2f)$. Where $f\ne0$,
\[
 D_-(\rho^2 f)=D_-\bigg(\frac{\alpha^2}{\bar f}\bigg)
 =2\rho\,\frac{f}{|f|}D_-\alpha
\]
since $D_-\bar f=0$. This proves \eqref{direction-id}.\qed

\section{The vanishing flux condition}\label{turns}

We compare the spacing of directional maxima along a cut of the cylinder with the displacement of the curves joining them.
To prove Proposition~\ref{belt}, suppose \eqref{vanishing-flux} holds along a subsequence on a fixed cylinder in the coordinates \eqref{atlas}. Translate $s$ so that $0\in\operatorname{int} I_0$ and multiply $u$ by $\rho(0)^{1/4}$. By \eqref{data} and \eqref{rec}, locally in measure on a short interval about zero,
\begin{equation}\label{cylconv}
 E\longrightarrow e_0(s)=\sqrt{\rho(0)/\rho(s)}\in(3/4,5/4),\qquad m\longrightarrow1 .
\end{equation}
In this interval let $I,I^+$ be compact subintervals of positive length with $I\Subset I^+$. Let $x=(s,\theta)$.

Zero flux gives a periodic potential for measuring displacement in $s$. Since $u,u_\theta$ solve \eqref{pde}, the field $u_\theta\nabla u-u\nabla u_\theta$ has zero divergence and its $s$-component integrates to $2P_u=0$ over a period by \eqref{period}. Let $X$ be a primitive of $\rho$ in $s$ and let $K$ be the periodic potential satisfying
\begin{equation}\label{fluxK}
 \nabla K=-J(u_\theta\nabla u-u\nabla u_\theta),\qquad
 \dd K=E\,\dd X-2u_s\,\dd u+\dd(u u_s).
\end{equation}
The second identity follows from \eqref{pde} and \eqref{data}. On arcs where $|p|=o(1)$, $U=O(1)$ and $u$ is monotone, the last two terms integrate to $o(h)$.

\subsection{Local energy estimates and plane wave approximation}
To choose a cut with controlled energy we first rule out concentration of $E$. Let $\dd\ell$ denote Euclidean arclength.

\begin{lemma}\label{cyl:strong}
On $I^+\times\T_L$, $E\to e_0$ and $\nabla K\to0$ in $L^1$.
\end{lemma}
\begin{proof}
Work on an interior disk $D_{3r}$ in translated coordinates with $|x||\nabla\log\rho|\le1$. First we confine the components of $\{E>3\}$ that meet $D_r$. Use \eqref{weighted-tensor} with smooth $\varphi(v)$ equal to zero for $E\le2$ and one for $E\ge5/2$. Let $\chi\in C_c^\infty(D_{3r})$ equal one on $\overline D_{2r}$ and extend $A=\chi R_\varphi/\rho$ by zero. By \eqref{cylconv}, $|\{E>2\}\cap D_{3r}|=o(1)$. Thus \eqref{band} and \eqref{projbound}--\eqref{cylerror} give
\begin{equation}\label{cyl:confine}
 \|A\|_1+\|\diver A\|_1
 \lesssim_{g,\chi} \|R_\varphi\|_1+\|\diver_g R_\varphi\|_1=o(1) .
\end{equation}
Indeed, $R_\varphi=0$ for $E\le2$ and $R_\varphi=g$ for $E\ge5/2$. Cutoff and connection terms are $O_{g,\chi}(|R_\varphi|_g)$.

If a component of $\{E>3\}$ joined $D_r$ to $\partial D_{2r}$, a simple polygonal arc in it up to the first hit would project onto an interval of length $\ge r/\sqrt2$ on one axis, say the horizontal one. By \eqref{cyl:confine} and Fubini choose vertical lines in the outer quarters of this interval with $\int |A|\,\dd\ell=o(1)$ on each. Close a subarc crossing strictly between the lines by vertical segments and a horizontal segment above $\supp A$. Since $A=\mathrm{Id}$ on the subarc, the absolute flux of the second row across it equals the distance between the lines. The divergence theorem \cite[\S C.2]{Evans} bounds this by $\|\diver A\|_1+o(1)=o(1)$, a contradiction. Mollification applies since $A$ is continuous with divergence in $L^1$.

Let $\Omega\subset D_{2r}$ be the union of all components of $\{E>3\}$ meeting $D_r$. To control the energy inside $\Omega$, now take smooth $\varphi(v)$ equal to zero for $E\le4$ and $E$ for $E\ge5$. For $\eta=\varphi'$ we have $\eta'=\eta=\varphi$ on the latter set. By \eqref{weighted-tensor}, $R_\varphi=0$ near $\partial\Omega$, so integration by parts on $\Omega$ has no boundary term. On $\Omega\cap\{4<E<5\}$, $R_\varphi$ and $\diver_g R_\varphi$ are $o(1)$ in $L^1$ as in \eqref{cyl:confine}. On $H=\Omega\cap\{E\ge5\}$, $R_\varphi=S$ is symmetric with trace $E$ by \eqref{covstress}. Let $Y=\sum_i x_i\partial_i$. The symmetric part of $\nabla_gY$ is $(1+\tfrac12 x\cdot\nabla\log\rho)g$ after lowering the index. Testing \eqref{cylform} against $Y$ thus gives
\[
 \tfrac12\int_H E\,\dd V_g
 \le -\int_\Omega(\diver_g R_\varphi)(Y)\,\dd V_g+o(1)
 \le C_g h\int_H E\,\dd V_g+o(1).
\]
Absorbing the last integral gives $\int_{D_r\cap\{E\ge5\}}E\,\dd V_g=o(1)$, hence $E\to e_0$ in $L^1_{\rm loc}$ by \eqref{cylconv}.

By \eqref{data} and \eqref{complex}, $|u_\theta|^2\le\rho E|m-1|^2/4$, so \eqref{cylconv} and the $L^1$ convergence give $u_\theta\to0$ in $L^2_{\rm loc}$. For an interior cutoff $\zeta$, testing \eqref{pde} for $u_\theta$ with $\zeta^2u_\theta$ gives
\[
 h^2\int|\nabla(\zeta u_\theta)|^2\,\dd x
 =\int(\rho\zeta^2+h^2|\nabla\zeta|^2)u_\theta^2\,\dd x=o(1).
\]
Thus $\nabla K\to0$ in $L^1_{\rm loc}$ by \eqref{fluxK} and Cauchy--Schwarz.
\end{proof}

We need small variation of $v$ at scale $h$ throughout the cylinder and control of $E,\nabla K$ at larger scales on one cut. On $I^+\times\T_L$ let
\begin{equation}\label{cyl:mass}
 g_h=|E-e_0|+|\nabla K|,\qquad
 \varepsilon=(hN+\|g_h\|_1)^{1/2}\longrightarrow0
\end{equation}
by \eqref{small} and Lemma~\ref{cyl:strong}. Fix $r_0>0$ so that every $D_{5r_0}(x)$ centered in $I\times\T_L$ embeds in $I^+\times\T_L$. Take $4h<r_0$.

\begin{lemma}\label{cyl:disks}
After translating $\theta$, the cut $\Sigma=I\times\{0\}$ satisfies $\int_\Sigma E\,\dd s\lesssim1$. Outside $O(\varepsilon/h)$ open disks of radius $2h$, we have
\begin{equation}\label{good}
 \begin{aligned}
 D_{4h}(x)\cap\Crit(u)&=\varnothing,\qquad
 \int_{D_{4h}(x)\cap\{1/4<E<6\}}q\,\dd y<\varepsilon
 &&(x\in I\times\T_L),\\
 \int_{D_r(x)}g_h\,\dd y&<\varepsilon r^2
 &&(x\in\Sigma,\ h\le r\le r_0).
 \end{aligned}
\end{equation}
\end{lemma}
\begin{proof}
Extend periodically and take centers in $I\times[0,L]$. By Vitali's covering lemma \cite[Theorem~1.24]{EG}, select disjoint $4h$-disks violating the first line of \eqref{good} whose fivefold dilates cover all offending centers. By \eqref{band} and \eqref{cyl:mass} there are $O(N+N/\varepsilon)=O(\varepsilon/h)$ such disks. For the second bound first allow all centers in the strip. Applying the same selection to disks violating this bound gives disjoint disks $B_j$ of radii $h\le r_j\le r_0$ with $\varepsilon\sum r_j^2\lesssim\|g_h\|_1$. For a disk $B$ let $5B$ be its concentric fivefold dilate. For $a\in[0,L]$ let $\Sigma_a=I\times\{a\}$. Each $5B_j$ meets $\Sigma_a$ for a set of $a$ of length at most $10r_j$. By Fubini, \eqref{cyl:mass} and Lemma~\ref{cyl:strong}, some $a$ satisfies
\[
 \sum_{j:\,5B_j\cap\Sigma_a\ne\varnothing}r_j\lesssim\varepsilon,\qquad
 \int_{\Sigma_a}E\,\dd s\lesssim1.
\]
Cover each intersection by $O(r_j/h)$ open disks of radius $2h$ and each dilated $4h$-disk by $O(1)$ such disks. Translate $a$ to zero.
\end{proof}

Call the closures of these disks exceptional. Points outside their interiors are good. All $o(1)$ estimates below are independent of the good points and arcs.

\begin{lemma}\label{cyl:wave}
At any good $x$ with $1/2\le E(x)\le2$, we have $1/4<E<6$ on $D_h(x)$ and, for some unit vector $e\in\mathbb R^2$ and phase $\xi\in\mathbb R$,
\begin{equation}\label{cyl:plane}
 U(x+hz)=\sqrt{E(x)}\cos\big(\sqrt{\rho(x)}\,e\cdot z+\xi\big)+o(1)
 \quad\text{in } C^3(\overline D_1).
\end{equation}
At good $x\in\Sigma$, $E(x)=e_0(s)+o(1)$ and \eqref{cyl:plane} holds on any fixed disk with $e=(1,0)$.
\end{lemma}
\begin{proof}
Let $z=(z_1,z_2)$ be the rescaled variable and evaluate all fields at $x+hz$. By \eqref{data}, $\nabla_z U=p$ and $\nabla_z^2U=h\nabla^2u$. By \eqref{good}, $p\ne0$ on $D_4$. To pass from a bound on a circle to its interior, use \eqref{cyl:angle}, which here reads
\[
 \diver_z(b\nabla_z v)=-\Delta_z\log\rho=O(h^2),\qquad b=\rho E/|p|^2\ge1.
\]
Let $w$ be $v$ truncated to $[\log(1/4),\log6]$. By \eqref{angle} and \eqref{good}, $\int_{D_4}|\nabla_z w|^2\le\varepsilon$. Fubini and Cauchy--Schwarz give $\operatorname{osc}_{\partial D_R}w\lesssim\sqrt\varepsilon$ for some $3<R<4$. For fixed $h$, $b$ is bounded on $\overline D_R$. In the absence of lower order terms only $b\ge1$ enters the maximum estimate \cite[Theorem~8.16]{GT}. Applying it to $\pm v-\sup_{\partial D_R}(\pm v)$ gives
\[
 \sup_{D_R}(\pm v)\le\sup_{\partial D_R}(\pm v)+Ch^2,\qquad
 \operatorname{osc}_{D_3} w\lesssim\sqrt\varepsilon+h^2 ,
\]
where the second bound uses monotone $1$-Lipschitz truncation. Since $1/2\le E\le2$ at the center or, for $x\in\Sigma$, somewhere in $D_1$ by \eqref{good}, truncation is inactive on $D_3$ and $\operatorname{osc}_{D_3}E=o(1)$.

Interior estimates for \eqref{pde} in the form $-\Delta_z U=\rho U$ \cite[Chs.~6 and~9]{GT} give subsequential convergence in $C^3(\overline D_1)$ to $W$ with
\begin{equation}\label{cyl:limit}
 -\Delta W=aW,\qquad W^2+a^{-1}|\nabla W|^2=B,\qquad a=\lim\rho(x),\quad B=\lim E(x)>0 .
\end{equation}
By \eqref{cyl:limit}, $W$ is nonconstant. Where $\nabla W\ne0$, let $W=\sqrt B\cos\varphi$ with $0<\varphi<\pi$. Then $|\nabla\varphi|^2=a$ and $\Delta\varphi=0$, so $2|\nabla^2\varphi|^2=\Delta|\nabla\varphi|^2=0$. This local plane wave agrees with $W$ throughout $D_1$ by analyticity of the harmonic extension $(z,y)\mapsto e^{\sqrt a\,y}W(z)$ on $D_1\times\mathbb R$ \cite[\S2.2.3, Theorem~10]{Evans}. This proves \eqref{cyl:plane} by compactness.

On the cut, \eqref{cyl:mass} and \eqref{good} give $E-e_0(s),\nabla K\to0$ in $L^1_{\rm loc}(\dd z)$, so $U$ is locally bounded in $L^2$. Interior estimates give $C^3_{\rm loc}$ convergence along a subsequence and \eqref{cyl:limit} with $B=\lim e_0(s)$. By \eqref{fluxK}, $K_s=U_{z_2}^2-UU_{z_2z_2}$ in the rescaled variables. Its locally uniform limit must equal its $L^1_{\rm loc}$ limit, so
\[
 0=W_{z_2}^2-WW_{z_2z_2}=aB(e\cdot(0,1))^2 .
\]
The phase absorbs the sign of $e=\pm(1,0)$.
\end{proof}

\subsection{Curves of maxima}
To follow maxima as the direction in \eqref{cyl:plane} varies, let $\nu$ be a local unit eigenvector for the smaller eigenvalue of $h\nabla^2u$ wherever simple. Consider
\begin{equation}\label{cyl:crest}
 U>1/3,\qquad p\cdot\nu=0 .
\end{equation}
At a good point $x$ of \eqref{cyl:crest} with $1/2\le E\le2$, \eqref{cyl:plane} gives $h\nabla^2u=-\rho U e\otimes e+o(1)$ and $p=(p\cdot e)e+o(1)$. Thus $u$ has a strict local maximum in direction $\nu$. Up to sign $\nu=e+o(1)$, so $p\perp\nu$ and \eqref{data} give
\begin{equation}\label{cyl:smallp}
 |p|=o(1),\qquad U=\sqrt E+o(1),\qquad
 h(\nabla^2u)p=o(|p|),\qquad h\nabla E=2Up+o(|p|).
\end{equation}
On $D_{ch}(x)$ for small fixed $c>0$, the eigenvalue gap stays bounded below. By \eqref{cyl:plane}, $\nu=e+o(1)$ in $C^1$ in scaled variables. Hence
\begin{equation}\label{cyl:graph}
 h\nabla(p\cdot\nu)=-\rho U\nu+o(1),\qquad
 h\partial_{\nu(x)}(p\cdot\nu)\le-c .
\end{equation}
Thus $\{p\cdot\nu=0\}$ lies on one graph of bounded slope over $\nu(x)^\perp$ by monotonicity and the implicit function theorem \cite[Theorem~15.1]{Deimling}. Since $p\ne0$ at good points, orient the curves by increasing $U$. The unit tangent is $p/|p|+o(1)$ by \eqref{cyl:graph}, so in arclength $\ell$, \eqref{cyl:smallp} gives
\begin{equation}\label{cyl:monotone}
 h\frac{\dd U}{\dd\ell}=(1+o(1))|p|,\qquad
 h\frac{\dd E}{\dd\ell}=(2U+o(1))|p|.
\end{equation}
In particular $E$ increases strictly. On any such subarc from $x$ to $y$, $\int|\dd u|=h(U(y)-U(x))\lesssim h$, independently of its length. Hence \eqref{fluxK} and \eqref{cyl:smallp} give
\begin{equation}\label{cyl:fluxarc}
 K(y)-K(x)=\int_x^y E\,\dd X+o(h).
\end{equation}

Cut along $\Sigma$ to obtain $R=I\times[0,L]$. Let $\mathcal S$ consist of the $s\in\operatorname{int} I$ where $(s,0)$ satisfies \eqref{cyl:crest} outside the exceptional disks. Let $n=\#\mathcal S$. We have
\begin{equation}\label{cyl:starts}
 n\approx h^{-1},\qquad |s-r|\ge ch\quad(s,r\in\mathcal S,\ s\ne r).
\end{equation}
Indeed, by Lemma~\ref{cyl:wave} we may choose the sign so that $\nu=(1,0)+o(1)$ locally, so $h\partial_s(p\cdot\nu)\le-c$ on $D_{ch}(s,0)$ by \eqref{cyl:graph}, giving transversality and separation. Fix $C_0>4\pi/\min_I\sqrt\rho$ and partition $I$ into intervals of length $C_0h$ up to a remainder. Those meeting the disks have total length $O(\varepsilon)$ by Lemma~\ref{cyl:disks}. On each remaining interval apply \eqref{cyl:plane} at its midpoint. The phase traverses $[-\pi/4,\pi/4]$ modulo $2\pi$ on a subinterval where $U>1/3$ and $p\cdot\nu$ changes sign.

By periodicity the oriented tangent at $s\in\mathcal S$ points into $R$ at one of $(s,0),(s,L)$ and out at the other. Start at the entering copy and stop at the first hit of a closed exceptional disk, $\{E=2\}$ or $\partial R$ after entry, in that order of priority. Initially $1/2<E<3/2$ by Lemma~\ref{cyl:wave}. By \eqref{cyl:smallp}--\eqref{cyl:monotone} the gap persists and $U$ stays above $1/3$. For fixed $u$, $|p|$ has a positive minimum on the compact good set. Thus \eqref{cyl:monotone} bounds the length and the arc extends to a stopping point. Strict increase of $U$ and local uniqueness make the arcs simple and disjoint.

\begin{lemma}\label{cyl:count}
All but $o(n)$ arcs end on $\partial R$ away from the disks and $\{E=2\}$.
\end{lemma}
\begin{proof}
Let $\gamma$ range over the arcs in $R$ and let $\Gamma$ be their union. For $x\in\Gamma$ and $0<d\le ch$, \eqref{cyl:graph} gives $\int_{\Gamma\cap D_d(x)}\dd\ell\lesssim d$. Each arc meeting $D_{ch/4}(x)$ starts in $D_{ch/2}(x)$ or has length at least $ch/4$ there. By \eqref{cyl:starts} only $O(1)$ arcs meet $D_{ch/4}(x)$. Cover the contacts on each exceptional circle of radius $2h$ by $O(1)$ such disks. This gives $O(\varepsilon/h)$ stops, including copies along the cut.

To count arcs reaching $E=2$, we bound the total increase of $E$ by the integral of $q$. Let $B_x=D_{\eta h|p(x)|}(x)$ for $x\in\Gamma$, with $\eta>0$ small and fixed. On $5B_x\subset D_{ch}(x)$, \eqref{cyl:smallp} and the bound $h|\nabla p|+h^2|\nabla^2 E|\lesssim1$ from \eqref{cyl:plane} give $|p|\approx |p(x)|$ and $h|\nabla E|\gtrsim |p(x)|$. Thus $q\gtrsim h^{-2}$ by \eqref{angle}, and the length bound gives
\[
 h^{-1}\int_{\Gamma\cap5B_x}|p|\,\dd\ell\lesssim |p(x)|^2\lesssim_\eta\int_{B_x}q\,\dd y .
\]
Select disjoint $B_x$ whose fivefold dilates cover $\Gamma$ \cite[Theorem~1.24]{EG}. The disks lie in $\{1/4<E<6\}$ within three periods. Summing and using \eqref{band}, \eqref{cyl:monotone}, \eqref{small} and \eqref{cyl:starts} gives $\sum_\gamma\operatorname{osc}_\gamma E\lesssim N=o(n)$. Each arc reaching $E=2$ contributes at least $1/2$.
\end{proof}

To bound displacement in $s$, weight the increase of $E$ by distance to the cut. On an arc $\gamma$ starting at $z_0=(s_0,a)$ choose $X(s_0)=K(z_0)=0$ in \eqref{fluxK} and let
\begin{equation}\label{cyl:weight}
 t=\min\{\theta,L-\theta\},\qquad I_\gamma=\int_\gamma t\,\dd E .
\end{equation}
We claim that for $x=(s,\theta)\in\gamma$,
\begin{equation}\label{cyl:shiftbound}
 |s-s_0|\lesssim |X(s)|\le o(1)(h+t+I_\gamma).
\end{equation}

Let $r=h+\sqrt{(s-s_0)^2+t^2}$, using the shorter distance around the cylinder. We first prove
\begin{equation}\label{cyl:Kpoint}
 |K(x)|=o(r).
\end{equation}
Take nearest lifts of $z_0,x$. Let $Q$ be the square of side $4r$ centered at $z_0$, intersected with $I^+\times\mathbb R$. Both lifts have distance $\gtrsim r$ from $\partial Q$ since $I\Subset I^+$ and $r$ is bounded. We have $\int_Q|\nabla K|\lesssim\varepsilon r^2$ by \eqref{good} at $z_0$ if $3r\le r_0$, and by \eqref{cyl:mass} and periodicity otherwise. By Fubini, surround each lift by an axis-parallel rectangle with sides within $\sqrt\varepsilon r$ of the lift. Choose the sides so that $\int|\nabla K|\,\dd\ell\lesssim\sqrt\varepsilon r$ on each full chord of $Q$ containing a side. The chords form a connected grid on which $\operatorname{osc}K\lesssim\sqrt\varepsilon r$.

Lift the subarc from $z_0$ to $x$ separately from each end until it first exits the corresponding rectangle. On each lifted piece $\operatorname{osc} X\lesssim\sqrt\varepsilon r$. For any subarc $[a,b]$ of the piece, monotonicity and $1/2\le E\le2$ give
\[
 \bigg|\int_a^b E\,\dd X\bigg|
 =\bigg|E(b)(X(b)-X(a))-\int_a^b(X-X(a))\,\dd E\bigg|
 \le4\operatorname{osc}_{[a,b]}X .
\]
Thus $\operatorname{osc}K\lesssim\sqrt\varepsilon r+o(h)$ on each piece by \eqref{cyl:fluxarc}. The grid bound and periodicity give \eqref{cyl:Kpoint}, also if the whole subarc stays in one rectangle.

Let $F(x)=\int_{z_0}^x E\,\dd X$ along $\gamma$. Integrate $\dd X=E^{-1}\dd F$ by parts, then use $F=K+o(h)$ from \eqref{cyl:fluxarc} and $\int_\gamma E^{-2}\,\dd E\le2$ to obtain
\[
 X(s)=\frac{K(x)}{E(x)}+\int_{z_0}^x\frac{K}{E^2}\,\dd E+o(h).
\]
By \eqref{cyl:Kpoint}, $|K(x)|\le o(1)(h+t+|X(s)|)$. Absorbing the pointwise $o(1)|X(s)|$ and using \eqref{cyl:weight} yields
\begin{equation}\label{cyl:absorb}
 |X(s)|\le o(1)\bigg(h+t+I_\gamma+\int_\gamma |X|\,\dd E\bigg).
\end{equation}
Integrate \eqref{cyl:absorb} against $\dd E$ on $\gamma$ and use $\int_\gamma\dd E\le3/2$ to absorb the last integral. Then $\int_\gamma |X|\,\dd E=o(1)(h+I_\gamma)$, and \eqref{cyl:absorb} gives \eqref{cyl:shiftbound}.

\subsection{Proof of Proposition~\ref{belt}}
Since $I_\gamma\le L$ by \eqref{cyl:weight}, \eqref{cyl:shiftbound} confines starts of arcs hitting a vertical side to an $o(1)$ neighborhood of $\partial I$. By \eqref{cyl:starts} and Lemma~\ref{cyl:count}, $n-o(n)$ arcs end on horizontal sides away from disks and corners. Call them complete. For a complete arc $\gamma$ with endpoint projections $s,r\in\mathcal S$, strict increase of $U$ and periodicity give $s\ne r$. By \eqref{cyl:starts} and \eqref{cyl:shiftbound}, there exists $\delta_h>0$ independent of $\gamma$ such that
\begin{equation}\label{cyl:endpoint}
 ch\le |r-s|\le\delta_h(h+I_\gamma),\qquad \delta_h\to0 .
\end{equation}

To bound $I_\gamma$ by Green's formula we close arcs along the cut. Terminal projections are distinct since the arcs are disjoint and point out of $R$ at only one copy of each $r$. Thus at $n-o(n)$ points $s\in\mathcal S$ one complete arc ends and another starts at the opposite copy.

At each such $s$, if either arc returns to its initial side, choose one such arc. Otherwise choose both crossings, $\gamma_-$ arriving and $\gamma_+$ departing at $s$. They start on the same side. Join endpoints on each side by a horizontal segment. The arcs are simple and disjoint with interiors in $\operatorname{int}R$, so this gives a Jordan curve bounding $\Omega_s$ \cite[Theorem~63.4]{Munkres}. Let $J_s$ be the smallest closed interval containing the chosen endpoint projections.

Let $y=\theta$ or $L-\theta$ vanish on the initial side. By \eqref{cyl:weight}, for a return $\gamma$, $|\int_\gamma E\,\dd y|=\int_\gamma y\,\dd E\ge I_\gamma$. For two crossings, integration by parts and periodicity give
\[
 \int_{\gamma_-}E\,\dd y=LE(s,0)-\int_{\gamma_-}y\,\dd E,\qquad
 \int_{\gamma_+}E\,\dd y=LE(s,0)+\int_{\gamma_+}(L-y)\,\dd E .
\]
The boundary traverses one crossing forward and the other backward, so the terms $LE(s,0)$ cancel. Since $t=\min\{y,L-y\}$, both cases give
\begin{equation}\label{cyl:increment}
 \sum_\gamma I_\gamma\le \bigg|\int_{\partial\Omega_s}E\,\dd\theta\bigg|,
\end{equation}
where the sum is over the chosen arcs.

To remove derivatives of $E$ from the area integral, let $\beta=E\,\dd\theta-(2u_\theta/\rho)\,\dd u$. Let $|\dd\beta|$ denote the total variation measure of $\dd\beta$. By \eqref{pde} and \eqref{data},
\begin{equation}\label{cyl:rellich}
 \dd\beta=\frac{\rho'}{\rho^2}(u_\theta^2-u_s^2)\,\dd s\wedge\dd\theta,\qquad
 |\dd\beta|\lesssim E\,\dd s\,\dd\theta .
\end{equation}
By \eqref{cyl:smallp}--\eqref{cyl:monotone}, $\int_\gamma|u_\theta\,\dd u|=o(h)$. On horizontal segments $|\beta(\partial_s)|\le E$ by \eqref{data}. Since each chosen arc has an endpoint over $s$, \eqref{cyl:endpoint}, \eqref{cyl:increment} and Green's formula \cite[\S C.2]{Evans} give
\begin{equation}\label{cyl:span}
 ch\le |J_s|\le\delta_h\bigg(2h+\sum I_\gamma\bigg)
 \lesssim\delta_h\bigg(h+\int_{J_s} E(\sigma,0)\,\dd\sigma+\int_{\Omega_s}|\dd\beta|\bigg).
\end{equation}

Select disjoint closed $J_s$ greedily in decreasing order of length. Their triples cover all $n-o(n)$ points, each triple containing $O(|J_s|/h)$ by \eqref{cyl:starts} and \eqref{cyl:span}. Disjoint intervals exclude shared arcs and intersecting horizontal segments. Since arc interiors avoid $\partial R$, the selected Jordan curves are disjoint. None can enclose another since each meets $\partial R$ and $\Omega_s\subset\operatorname{int}R$. Thus the selected regions are disjoint. Summing \eqref{cyl:span} and using \eqref{cyl:rellich} and Lemmas~\ref{cyl:strong}--\ref{cyl:disks}, we obtain
\[
 1\lesssim nh\lesssim\sum |J_s|
 \lesssim\delta_h\bigg(nh+\int_\Sigma E\,\dd s+\int_R|\dd\beta|\bigg)=o(1),
\]
a contradiction.\qed

\section{Prescribing the number of critical points}\label{sec:prescribed}

We construct the metric in Theorem~\ref{prescribed} one frequency at a time, preserving the critical point counts at all previously chosen frequencies.
For eventually bounded $F$, Jakobson and Nadirashvili \cite{JN} give the required sequence. Assume $\limsup_{\lambda\to\infty}F(\lambda)=\infty$. Since $F$ need not be continuous, we preserve each chosen frequency exactly.

\subsection{The amplitude equation}
A single angular mode reduces the count to one variable. A quarter turn makes the linearized amplitude equation invertible. Let $\Lambda$ be the lattice generated by $(2\pi,\pi/2)$ and $(0,2\pi)$. On $\mathbb R^2/\Lambda$, identified with $\T^2$ by $(s,t)\mapsto(s,t-s/4)$, let $g=\rho(s)(\dd s^2+\dd t^2)$ with $\rho>1$ smooth and even on $\T$. Let primes denote $s$-derivatives. For $0<h\le1$, positive $a\in C^2(\T)$ and $(s,t)\in\mathbb R^2$ let
\begin{align}
 \alpha(s)&=h^{-1}\int_0^s\frac{\dd x}{a(x)},&
 u(s,t)&=\sqrt{a(s)}\cos(t-\alpha(s)),\label{oscillation}\\
 \mathcal P_h(a)&=a^{-2}+h^2\bigg(1-\frac{(\sqrt a)''}{\sqrt a}\bigg),&
 \mathcal J(a)&=\int_\T a^{-1}\,\dd s .\label{amplitude}
\end{align}
By \eqref{oscillation}--\eqref{amplitude}, $(a\alpha')'=0$, so $-h^2\Delta u=\mathcal P_h(a)u$ and $\alpha(s+2\pi)-\alpha(s)=\mathcal J(a)/h$. Thus \eqref{pde} gives an eigenfunction of frequency $h^{-1}$ on the quotient if
\begin{equation}\label{phasegrid}
 \mathcal P_h(a)=\rho,\qquad \mathcal J(a)\in 2\pi h(\mathbb Z+\tfrac14).
\end{equation}
By \eqref{oscillation}, for each $s$, $u_t=0$ at two angles, where $u_s=\pm(\sqrt a)'$. Hence
\begin{equation}\label{count}
 \#\Crit(u)=2\#\{s\in\T:a'(s)=0\}.
\end{equation}

For integers $k\ge0$ let $C^k_{\rm even}(\T)=\{f\in C^k(\T): f(-s)=f(s)\}$. To vary $\rho$ at fixed $h$, let $a$ be an even solution of \eqref{phasegrid}. Let $D$ denote the Fr\'echet derivative. Since $\partial_\alpha=ha\partial_s$ by \eqref{oscillation}, for $v\in C^2(\T)$ differentiation of \eqref{amplitude} gives
\begin{equation}\label{amplin}
 D\mathcal P_h(a)[av]=-\frac{2v}{a^2}-\frac{h^2}{2a}(av')'
 =-\frac{v_{\alpha\alpha}+4v}{2a^2}.
\end{equation}
The quarter turn in \eqref{phasegrid} makes the homogeneous solutions $\cos(2\alpha),\sin(2\alpha)$ antiperiodic. Thus for periodic forcing the map on initial data $X=(v(0),v'(0))$ over one period is $X\mapsto-X+B$ for some $B\in\mathbb R^2$ \cite[Ch.~3, \S\S3, 5]{CL}. The fixed point $B/2$ gives the unique periodic solution. For even forcing this solution is even by reflection.

Hence $D\mathcal P_h(a):C^2_{\rm even}(\T)\to C^0_{\rm even}(\T)$ is an isomorphism. Let $\mathcal A$ be the smooth local inverse of $\mathcal P_h$ at $\rho$ with $\mathcal A(\rho)=a$ \cite[Theorem~15.2]{Deimling}. By \eqref{amplitude}, $\mathcal A$ preserves smoothness. Let $\Phi=\mathcal J\circ\mathcal A$. For $v\in C^2_{\rm even}(\T)$ and $f=D\mathcal P_h(a)[av]$, integration of $a f$ in \eqref{amplin} gives
\begin{equation}\label{phase-derivative}
 D\Phi(\rho)[f]=-\int_\T\frac{v}{a}\,\dd s
 =\frac12\int_\T af\,\dd s .
\end{equation}

\subsection{Preserving the frequencies}\label{sec:phases}
Let $\rho$ be nonconstant but constant near $0$. For an integer $m\ge0$, assume \eqref{phasegrid} holds for distinct $h_1,\ldots,h_m\in(0,1]$ with positive even $a_i$ having only simple stationary points. Let $\mathcal A_i,\Phi_i$ be the corresponding maps.

To adjust all $m+1$ phases without changing the count, we reparametrize the new amplitude in the directions suggested by \eqref{phase-derivative}. Extend \eqref{amplitude} to $h$ near zero and let $a_0=\rho^{-1/2}$ and $\mathbf a=(a_0,\ldots,a_m)^T$, so $\mathcal P_0(a_0)=\rho$. For $a$ near $a_0$ in $C^3_{\rm even}(\T)$ and small $z\in\mathbb R^{m+1}$ let
\begin{equation}\label{phase-change}
 \phi_z(s)=s+\rho'(s)\mathbf a(s)^Tz,\qquad b=a\circ\phi_z .
\end{equation}
Since $\phi_z$ is an odd circle diffeomorphism equal to the identity near $0$, $b$ is even and $b'=(a'\circ\phi_z)\phi_z'$ preserves the number and simplicity of stationary points. The map $(a,z)\mapsto b$ is $C^1$ into $C^2$. For a variation $(\dot a,\xi)$ of $(a,z)$ the chain rule gives
\[
 Db[\dot a,\xi]=\dot a\circ\phi_z+(a'\circ\phi_z)\rho'\mathbf a^T\xi .
\]
Let
\begin{equation}\label{phase-map}
 G(a,h,z)=\big(\mathcal J(b),(\Phi_i(\mathcal P_h(b)))_{i=1}^m\big)^T .
\end{equation}
At $a=a_0$, $\mathcal P_0(b)=\rho\circ\phi_z$ and $\mathcal J(b)=\int_\T\sqrt{\rho\circ\phi_z}\,\dd s$. Thus \eqref{phase-change}, \eqref{phase-map} and \eqref{phase-derivative} give
\begin{equation}\label{phase-gram}
 D_zG(a_0,0,0)=\frac12\int_\T(\rho')^2\mathbf a\mathbf a^T\,\dd s .
\end{equation}

If $\xi$ is a null vector of \eqref{phase-gram}, then $\mathbf a^T\xi=0$ on $\{\rho'\ne0\}$. Let $[0,s_*]$ be the maximal initial interval where $\rho=\rho(0)$. Since $s_*$ is a limit point of $\{\rho'\ne0\}$, all derivatives of $\mathbf a^T\xi$ vanish there. For $1\le i\le m$ let $\kappa_i=(\rho(0)h_i^{-2}-1)^{1/2}>0$. By \eqref{pde}, the coefficients of $\cos t,\sin t$ in \eqref{oscillation} for $h_i,a_i$ solve $y''+\kappa_i^2y=0$ on this interval. Their squares sum to $a_i$, so by parity
\[
 a_i(s)=a_i(0)+\frac{a_i''(0)}{4\kappa_i^2}(1-\cos(2\kappa_i s))\qquad(1\le i\le m).
\]
Thus $\mathbf a^T\xi$ vanishes on the interval by analyticity. Since $a_0$ is constant there, the even derivatives at zero give
\[
 \sum_{i=1}^m \xi_i a_i''(0)(4\kappa_i^2)^{j-1}=0\qquad(1\le j\le m).
\]
For $m\ge1$ the Vandermonde matrix is invertible since the $\kappa_i^2$ are distinct. Thus $\xi_i=0$ for $i\ge1$ since $a_i''(0)\ne0$. In all cases $a_0(0)\xi_0=0$, so $\xi=0$.

By \eqref{phase-gram} and the implicit function theorem \cite[Theorem~15.1]{Deimling}, the equation $G(a,h,z)=y$ for $y\in\mathbb R^{m+1}$ admits a local solution $z\to0$ as $(a,h,y)\to(a_0,0,G(a_0,0,0))$. For $h>0$ change only the first component of $G(a_0,0,0)$ to a point of $2\pi h(\mathbb Z+\tfrac14)$ within $\pi h$ of $\mathcal J(a_0)$. Taking this vector as $y$ in \eqref{phase-map} gives
\begin{equation}\label{adjust}
 \mathcal J(b)\in 2\pi h(\mathbb Z+\tfrac14),\qquad
 \Phi_i(\mathcal P_h(b))=\Phi_i(\rho)\quad(1\le i\le m).
\end{equation}

\subsection{Proof of Theorem~\ref{prescribed}}
We insert the prescribed stationary points near $0$ while keeping the new metric coefficient constant on a smaller interval. Let $c=a_0(0)$ and choose $r>0$ with $a_0=c$ on $[0,3r]\subset[0,\pi)$. Since $a_0$ is even about $\pi$, $-a_0'/\sin s$ extends smoothly to $[2r,\pi]$. By Sard's theorem \cite[\S\S2--3]{Milnor} let $\delta>0$ be an arbitrarily small regular value distinct from the value at $\pi$. Then $a_0'+\delta\sin s$ has only simple zeros on $[2r,\pi]$. Let $k$ count them, including $\pi$.

Choose $\lambda$ arbitrarily large with $F(\lambda)>k$. Let $h=1/\lambda$, $n=\lceil F(\lambda)\rceil$ and $\kappa=\lambda/c$. To insert $2n$ zeros in $(0,r)$ let $\theta\in C^\infty([0,\pi])$ satisfy
\begin{equation}\label{insert:phase}
 \theta(s)=2\kappa s\text{ near }0,\qquad \theta'>0\text{ on }[0,r),\qquad
 \theta=(2n+\tfrac12)\pi\text{ on }[r,\pi].
\end{equation}
For $\theta'$, cut off $2\kappa$ sufficiently close to $0$, then add a positive bump on an overlapping interval $(r_0,r)$, $r_0>0$, to reach the prescribed integral.

Let $0\le\chi\le1$ be smooth, one on $[0,r]$ and zero on $[2r,\pi]$. For $\tau>0$ let
\begin{equation}\label{insert}
 a(0)=\sqrt{c^2+\tau^2}-\tau,\qquad
 a'=a_0'+(1-\chi)\delta\sin s+2\kappa\tau\chi\sin\theta
 \quad(0\le s\le\pi).
\end{equation}
Since $a'$ is odd about both endpoints, $a$ extends smoothly by even reflection. Near $0$, \eqref{amplitude}, \eqref{insert:phase} and \eqref{insert} give
\begin{equation}\label{patch}
 a=\sqrt{c^2+\tau^2}-\tau\cos(2\kappa s),\qquad
 \mathcal P_h(a)=c^{-2}+h^2 ,
\end{equation}
since $(\sqrt a)''/\sqrt a=\kappa^2(c^2/a^2-1)$. By \eqref{insert:phase} and \eqref{insert}, $a'$ has $2n$ simple zeros in $(0,r)$ and is positive on $[r,2r]$ since $\sin\theta=1$ there. Both endpoints $0,\pi$ are simple zeros. Reflection gives
\begin{equation}\label{insert-count}
 \#\{s\in\T:a'(s)=0\}=4n+2k\approx F(\lambda),
\end{equation}
since $k<F(\lambda)\le n\le2F(\lambda)$.

For any fixed $j\ge1$, choose $\delta$ small, then $\lambda$ large and finally $\tau$ small with $\theta,\kappa$ fixed. By \eqref{insert} this makes $h+\|a-a_0\|_{C^{j+2}}$ arbitrarily small. In \eqref{phase-change}--\eqref{adjust}, $\phi_z\to\mathrm{Id}$ smoothly, so $b\to a_0$ in $C^{j+2}$ and $\mathcal P_h(b)\to\rho$ in $C^j$. Both \eqref{patch} and \eqref{insert-count} hold for $b$.

Start with $\rho_0$ as in Section~\ref{sec:phases} and a closed $C^0_{\rm even}$ ball $B_0$ about it containing only nonconstant coefficients greater than one. At step $j$ apply the construction with $\rho=\rho_{j-1}$, $m=j-1$ and $a_i=\mathcal A_i(\rho)$ for $i<j$. Choose $\lambda_j>j$ larger than all earlier frequencies so that, with $h_j=1/\lambda_j$,
\begin{equation}\label{insert:nesting}
 \rho_j=\mathcal P_{h_j}(b)\in\operatorname{int}_{C^{j-1}_{\rm even}} B_{j-1},
 \qquad \Phi_i(\rho_j)=\Phi_i(\rho_{j-1})\quad(1\le i<j).
\end{equation}
By \eqref{patch}, $\rho_j$ is constant near $0$.

Let $\mathcal A_j$ be the local inverse of $\mathcal P_{h_j}$ with $\mathcal A_j(\rho_j)=b$ and $\Phi_j=\mathcal J\circ\mathcal A_j$. Choose a closed $C^j_{\rm even}$ ball $B_j\subset B_{j-1}$ about $\rho_j$ of radius $<2^{-j}$ so that for $q\in B_j$, $\mathcal A_j(q)$ is defined, positive and has the count in \eqref{insert-count} with all stationary points simple. This follows from continuity into $C^2$ since $|b''|$ is bounded below near the zeros of $b'$ and $|b'|$ away from them.

By \eqref{insert:nesting} and the radius bound, $(\rho_j)$ is Cauchy in every $C^k$ and converges to $\rho_\infty\in\bigcap_jB_j$. For each $i$, $\Phi_i(\rho_\infty)=\Phi_i(\rho_i)$ by \eqref{insert:nesting} and continuity, so \eqref{adjust} gives \eqref{phasegrid} at $h_i$ with $a=\mathcal A_i(\rho_\infty)$. Let $u_i$ be the resulting eigenfunction \eqref{oscillation} for the metric with coefficient $\rho_\infty$. Then \eqref{count} and \eqref{insert-count} give $\#\Crit(u_i)\approx F(\lambda_i)$.\qed

\section{Proof of Theorem~\ref{thm:length}}\label{sec:measure}

We bound the length of $\Crit(u)$ by a regularized Bochner inequality at high frequencies and by Yomdin's zero set estimate on each remaining eigenspace.
Let $u$ satisfy \eqref{eq:schrodinger} with $V\in C^\infty(M)$. We omit $g$ on Riemannian derivatives and norms. Let $X=\nabla u$ and $A=\nabla^2u$, viewed as a symmetric endomorphism with the Hilbert--Schmidt norm.

\subsection{A regularized integral estimate}
For $\varepsilon>0$ the kernel $\varepsilon^2(t^2+\varepsilon^2)^{-3/2}$ has mass two on $\mathbb R$. To recover arclength across $\Crit(u)$ let
\begin{equation}\label{meas:aux}
 w=(|X|^2+\varepsilon^2)^{1/2},\qquad
 H=(w^2+\lambda^2 u^2)^{1/2},\qquad
 P_\varepsilon=\frac{\varepsilon^2|A|^2}{w^3H}.
\end{equation}
Following Dong's use of logarithmic energy \cite[Theorem~3.3]{Dong}, we take $\log(H+w)$ since its derivative in $w$ at fixed $u$ is $1/H$.

\begin{proposition}\label{prop:measure}
For every $\varepsilon>0$,
\begin{equation}\label{meas:bound}
 \int_M P_\varepsilon\,\dd V_g\lesssim_{g,V}\lambda^2 .
\end{equation}
\end{proposition}
\begin{proof}
Let $B=A-(\tr A)\mathrm{Id}$. Diagonalizing $A$ and using $\tr A=(V-\lambda^2)u$ from \eqref{eq:schrodinger} gives
\[
 |AX|^2+|BX|^2=|A|^2|X|^2,\qquad
 w\nabla w=AX,\qquad H\nabla H=BX+VuX .
\]
Thus Cauchy--Schwarz and \eqref{meas:aux} give
\begin{equation}\label{meas:grad}
 |\nabla w|^2+|\nabla H|^2
 \le |A|^2-\frac{\varepsilon^2|A|^2}{w^2}+\frac{V^2|X|^2}{\lambda^2}.
\end{equation}
Using $H\nabla H-w\nabla w=\lambda^2uX$ from \eqref{meas:aux} to combine the gradient terms, we obtain
\begin{equation}\label{meas:chain}
 wH\Delta\log(H+w)
 =\tfrac12\Delta w^2-|\nabla w|^2-|\nabla H|^2
   +\lambda^2\frac{wu\Delta u+H|X|^2}{H+w}.
\end{equation}
Indeed, on expanding the left side one uses
\[
 \frac{H|\nabla H|^2+w|\nabla w|^2}{H+w}
 -\frac{wH|\nabla(H+w)|^2}{(H+w)^2}
 =\frac{|H\nabla H-w\nabla w|^2}{(H+w)^2}
 =\lambda^2\frac{H-w}{H+w}|X|^2 .
\]
By Bochner's formula \cite[\S9.2.1]{Petersen} and \eqref{eq:schrodinger},
\begin{equation}\label{meas:bochner}
 \tfrac12\Delta w^2=|A|^2+(K_g+V-\lambda^2)|X|^2+u\langle\nabla V,X\rangle.
\end{equation}
Substituting \eqref{meas:bochner} into \eqref{meas:chain} and using \eqref{meas:aux} and \eqref{meas:grad} gives
\[
\begin{aligned}
 wH\big(\Delta\log(H+w)-P_\varepsilon\big)
 &\ge K_g|X|^2+u\langle\nabla V,X\rangle-\lambda^{-2}V^2|X|^2\\
 &\quad +V(wH-\varepsilon^2)-\lambda^2\frac{w(H^2-\varepsilon^2)}{H+w}.
\end{aligned}
\]
Since $|X|^2\le wH$ and $\lambda |u||X|\le wH$, division by $wH$ and integration on $M$ give
\begin{equation}\label{meas:integral}
 \int_M P_\varepsilon\,\dd V_g
 \le\int_M\big(\lambda^2+\max\{-K_g,0\}+|V|+|\nabla V|+V^2\big)\,\dd V_g ,
\end{equation}
which implies \eqref{meas:bound}.
\end{proof}

\subsection{The length of the critical set}
For $\lambda^2\ge2\|V\|_\infty$, we recover length from Proposition~\ref{prop:measure} by proving
\begin{equation}\label{meas:fatou}
 \frac2\lambda\int_{\Crit(u)}(\lambda^2-V)\,\dd\mathcal H_g^1
 \le\liminf_{\varepsilon\downarrow0}\int_M P_\varepsilon\,\dd V_g .
\end{equation}
By Cheng's theorem \cite[Theorem~2.5]{Cheng}, $\Sing(u)$ is finite. At each other critical point, $\tr A=(V-\lambda^2)u\ne0$ by \eqref{eq:schrodinger}. The zero set of a component of $X$ with nonzero differential is locally a smooth curve $\Gamma$ containing all nearby critical points.

Let $s$ be arclength on $\Gamma$, $r$ signed distance and $\nu$ the unit normal. At each nonisolated critical point $(s,0)$, the difference quotients of $X|_\Gamma$ vanish along a sequence tending to $s$. Thus $A$ annihilates the tangent. Hence
\[
 A=(V-\lambda^2)u\,\nu\otimes\nu,\qquad a=|A|=(\lambda^2-V)|u|>0 .
\]
For fixed $t$, $|X(s,\varepsilon t)|/\varepsilon\to a|t|$. Thus by \eqref{meas:aux},
\begin{equation}\label{meas:slice}
 \int_{\mathbb R}\lim_{\varepsilon\downarrow0}\varepsilon P_\varepsilon(s,\varepsilon t)\,\dd t
 =\int_{\mathbb R}\frac{a^2\,\dd t}{\lambda|u(s,0)|(1+a^2t^2)^{3/2}}
 =\frac{2(\lambda^2-V(s,0))}{\lambda}.
\end{equation}
For any nonnegative smooth cutoff $\varphi$ in this chart, let $r=\varepsilon t$ and extend the integrand by zero. Since $\dd V_g=(1+O(|r|))\,\dd s\,\dd r$ and isolated points are countable, Fatou's lemma and \eqref{meas:slice} give
\[
 \liminf_{\varepsilon\downarrow0}\int_M\varphi P_\varepsilon\,\dd V_g
 \ge \frac2\lambda\int_{\Crit(u)}\varphi(\lambda^2-V)\,\dd\mathcal H_g^1 .
\]
Apply Fatou's lemma to a nonnegative partition of unity on $\{u\ne0\}$ subordinate to these charts and $M\setminus\Crit(u)$ to obtain \eqref{meas:fatou}.

Since $2(\lambda^2-V)\ge\lambda^2$, \eqref{meas:bound} and \eqref{meas:fatou} give \eqref{eq:length}. For $V=0$, \eqref{meas:integral} and \eqref{meas:fatou} give
\[
 2\lambda\mathcal H_g^1(\Crit(u))
 \le\lambda^2|M|+\int_M\max\{-K_g,0\}\,\dd V_g.
\]

Fix a remaining eigenvalue $\lambda^2$ admitting a nonconstant eigenfunction. Let $S$ be the $L^2$ unit sphere in its eigenspace. For $v\in S$ let $F_v=|\nabla v|^2$.

If $F_v$ vanishes to infinite order at $x$, so does $v-v(x)$, by the Taylor expansion of $\nabla v$. Strong unique continuation \cite[pp.~235--236]{Aronszajn} gives $v(x)\ne0$. By \eqref{eq:schrodinger}, $V-\lambda^2=\Delta v/v$ then vanishes to infinite order at $x$. Our hypothesis forces $V\equiv\lambda^2$, so the eigenspace consists of constants, a contradiction.

At $x\in\Crit(v)$ let $m$ be the vanishing order of $F_v$ in local coordinates. Taylor's formula gives $\sup_{D_r(x)}F_v\approx r^m$. By continuity in the finite-dimensional eigenspace, for some $r>0$ and all $v'$ near $v$ in $S$ we have
\begin{equation}\label{meas:yomdin}
 r^{m+1}\sup_{D_r(x)}|D^{m+1}F_{v'}|
 <2^{-m-2}\sup_{D_r(x)} F_{v'} .
\end{equation}
Thus by \eqref{meas:yomdin}, Yomdin's zero set estimate \cite{Yomdin} (see also \cite[\S10.1.2, p.~134]{YC}) applies with $k=m+1$ to $F_{v'}(x+r\,\cdot)$ divided by its supremum on $D_1$. Scaling back gives
\[
 \mathcal H_g^1(\Crit(v')\cap D_r(x))\lesssim_{g,m} r .
\]
A finite cover of $\{(x,v)\in M\times S:F_v(x)=0\}$ by these neighborhoods bounds the length independently of $v$. Only finitely many eigenvalues remain, proving \eqref{eq:length}.\qed

\section{Counting higher-order zeros}\label{sec:count}

We reduce Theorem~\ref{thm:count} to two estimates for a normalized logarithmic energy, one for its Laplacian on disks and one for its gradient on $M$.
Let $u$ satisfy \eqref{eq:schrodinger} with $V$ in the Kato class. Dividing by a positive ground state preserves vanishing orders and gives a $C^1$ quotient. We recover these orders from point masses of a Laplacian. Constants may depend on $g,V$.

\subsection{The ground state}
To estimate the drift after division, let $t>0$ and
\begin{equation}\label{eq:heat-operators}
 P_t=e^{t\Delta_g},\qquad R_t=\int_0^t P_s\,\dd s,\qquad
 J_t=\int_0^t s^{-1/2}P_s\,\dd s.
\end{equation}
By G\"uneysu \cite[Definition~2.6 and Theorem~2.9(a)]{Guneysu}, after a constant rescaling of time, \eqref{eq:kato} for $W\in L^1(M)$ is equivalent to $\|R_t|W|\|_\infty\to0$ as $t\downarrow0$. Compactness ensures the geometric hypotheses.

For $s>0$ let $q_s(x,y)$ be the kernel of $P_s$ with respect to $\dd V_g$ and $\nabla_x$ the Riemannian gradient in $x$. The Gaussian bounds \cite[(2.2)]{BSS} and the heat kernel estimates \cite[Corollary~5.3.5 and Theorem~5.5.3]{Hsu} give, for some $c>1$, small $s,t>0$ and all $h\in L^1(M)$,
\begin{equation}\label{eq:heat-gradient}
 |\nabla_x q_s(x,y)|_g\lesssim s^{-1/2}q_{cs}(x,y),\qquad
 |\nabla_gR_t h|_g\lesssim J_{ct}|h|.
\end{equation}
The second bound follows by integration since $\|\nabla_gP_sh\|_1\lesssim s^{-1/2}\|h\|_1$.

Let $a$ be the lowest eigenvalue of $-\Delta_g+V$ and $\phi\ge0$ a corresponding eigenfunction with $\|\phi\|_\infty=1$. Indeed, the spectrum is discrete, the form domain is $H^1(M)$ and eigenfunctions are continuous \cite[\S2.1, (2.1)]{BSS}. Taking absolute values preserves the Rayleigh quotient. In isothermal coordinates $g=\rho|\dd x|^2$,
\[
 -\Delta\phi+\rho(V-a)\phi=0,
\]
where $\rho(V-a)$ belongs locally to the planar Kato class by metric comparability. Harnack's inequality \cite[(C3) and Theorem~C.1.6]{Simon}, connectedness and compactness give $\min_M\phi>0$.

Let $v=u/\phi\in C(M)\cap H^1(M)$ and $b_0=2\nabla_g\log\phi$. Test \eqref{eq:schrodinger} and the ground state equation with $\phi\eta$ and $u\eta$, respectively, for bounded $\eta\in H^1(M)$. Subtracting and using $\phi\nabla_g u-u\nabla_g\phi=\phi^2\nabla_gv$ gives
\begin{equation}\label{eq:ground-div}
 \int_M\phi^2\langle\nabla_gv,\nabla_g\eta\rangle_g\,\dd V_g
 =(\lambda^2-a)\int_M\phi^2 v\eta\,\dd V_g .
\end{equation}
Taking $\eta=\xi/\phi^2$ for $\xi\in C^\infty(M)$ gives, in distributions,
\begin{equation}\label{eq:drift}
 d_0=-\langle b_0,\nabla_gv\rangle_g+av,\qquad \Delta_g v+\lambda^2v=d_0 .
\end{equation}

\begin{lemma}\label{lem:phi}
As $t\downarrow0$,
\begin{equation}\label{eq:heat-small}
 \|R_t(|b_0|_g^2)\|_\infty+\|J_t(|b_0|_g)\|_\infty\longrightarrow0 .
\end{equation}
\end{lemma}

\begin{proof}
Let $w=\log\phi$. Testing the equation for $\phi$ with $\eta/\phi$ gives $\Delta_g w=V-a-|b_0|_g^2/4\in L^1(M)$. Integrating $\partial_sP_sw=P_s\Delta_gw$ in $L^1$ yields
\[
 \tfrac14 R_t(|b_0|_g^2)=R_t(V-a)+w-P_tw\longrightarrow0
 \quad\text{in }L^\infty
\]
by continuity of $w$ and the Kato condition. Thus $\Delta_g w$ also satisfies \eqref{eq:kato} by the bound $|\Delta_g w|\le|V-a|+|b_0|_g^2/4$.

For nonnegative inputs, \eqref{eq:heat-operators} and the semigroup law give $J_tJ_{ct}\le\pi R_{(1+c)t}$ since $\int_0^s[\tau(s-\tau)]^{-1/2}\,\dd\tau=\pi$. Applying \eqref{eq:heat-gradient} to $w=P_tw-R_t\Delta_gw$ gives
\[
 \|J_t(|b_0|_g)\|_\infty
 \lesssim\sqrt t\,\|\nabla_gP_tw\|_\infty+
 \|R_{(1+c)t}|\Delta_gw|\|_\infty\longrightarrow0 .
\]
Since $P_t1=1$, we may subtract $w(x)$ in the integral for $\nabla_gP_tw(x)$. Thus \eqref{eq:heat-gradient} gives
\[
 \sqrt t\,|\nabla_gP_tw(x)|_g\lesssim P_{ct}(|w-w(x)|)(x)=o(1)
\]
uniformly in $x$ by continuity of $w$ and the Gaussian upper bound.
\end{proof}

\subsection{Regularity of the quotient}
\begin{lemma}\label{lem:quotient-regularity}
The quotient $v$ belongs to $C^1(M)\cap W^{2,2}(M)$.
\end{lemma}
\begin{proof}
To control the product with $b_0$, let $\dd\nu=(1+|b_0|_g)\,\dd V_g$. For $t>0$ and vector fields $X\in L^1(\dd\nu)$ let
\[
 F=\nabla_g\big(P_tv+(\lambda^2-a)R_tv\big),\qquad
 TX=\nabla_gR_t\langle b_0,X\rangle_g .
\]
Differentiating $v=P_tv-R_t\Delta_gv$ from \eqref{eq:heat-operators} and using \eqref{eq:drift} gives
\begin{equation}\label{eq:heat-contraction}
 \nabla_gv=F+T\nabla_gv .
\end{equation}
By \eqref{eq:heat-gradient}, $|TX|_g\lesssim J_{ct}(|b_0|_g|X|_g)$. Hence $\|T\|_{L^\infty\to L^\infty}=o(1)$ by \eqref{eq:heat-small}. By symmetry of $J_{ct}$,
\[
 \int_M |TX|_g\,\dd\nu
 \lesssim \int_M |b_0|_g|X|_g J_{ct}(1+|b_0|_g)\,\dd V_g
 \le o(1)\|X\|_{L^1(\dd\nu)}
\]
since $J_{ct}1=2\sqrt{ct}$.
For bounded $X$, truncation at $s=\varepsilon$ gives smooth fields converging uniformly to $F,TX$ by \eqref{eq:heat-small}. Thus $X\mapsto F+TX$ is a contraction on continuous fields and on $L^1(\dd\nu)$ for small $t$. Since $\nabla_gv\in L^1(\dd\nu)$ by Cauchy--Schwarz, uniqueness in \eqref{eq:heat-contraction} identifies it with the continuous fixed point \cite[\S9.2.1]{Evans}. Now \eqref{eq:drift} gives $\Delta_gv\in L^2$, hence $v\in W^{2,2}$ \cite[\S6.3.1, Theorem~1]{Evans}.
\end{proof}

\subsection{Point masses of the Laplacian}
To detect simultaneous zeros of $v$ and $\nabla_gv$, let
\begin{equation}\label{eq:quotient-energy}
 H=(|\nabla_gv|_g^2+\lambda^2v^2)^{1/2},\qquad \log 0=-\infty .
\end{equation}

For $w\in L^1(M)$ and $\xi\in C^\infty(M)$ let $\langle\Delta_g w,\xi\rangle=\int_M w\Delta_g\xi\,\dd V_g$.

\begin{proposition}\label{prop:log}
For some $\psi\in C(M)$ with $\|\psi\|_\infty\lesssim1$, the function $L=\log H-\psi$ belongs to $L^1(M)$ and satisfies
\begin{equation}\label{eq:lap}
 \Delta_g L\ge-C_{g,V}\lambda^2\,\dd V_g,\qquad
 (\Delta_g L)(\{z\})=2\pi(\ord_z u-1)\quad(u(z)=0).
\end{equation}
\end{proposition}

\begin{proof}
On $\{H>0\}$ omit the subscript $g$. Let $Q=H^2$, $X=\nabla v$ and $A=\nabla^2v$, viewed as a symmetric endomorphism. First take $v$ smooth and let $d_0=\Delta v+\lambda^2v$. By Bochner's formula \cite[\S9.2.1]{Petersen} and the product rule,
\[
 \begin{aligned}
 \tfrac12\Delta Q&=|A|^2+K_g|X|^2+\langle\nabla d_0,X\rangle+\lambda^2v\Delta v,\\
 \diver(d_0X)&=\langle\nabla d_0,X\rangle+d_0\Delta v .
 \end{aligned}
\]
Subtracting eliminates $\nabla d_0$ and gives
\begin{equation}\label{eq:cancel-drift}
 \tfrac12\Delta Q-\diver(d_0X)=|A|^2-(\Delta v)^2+K_g|X|^2 .
\end{equation}
Thus we need no derivative of $b_0$ in \eqref{eq:drift}. Let $Y=d_0X/Q$. By \eqref{eq:cancel-drift} and the quotient rule,
\begin{equation}\label{eq:corrected}
 Q(\Delta\log H-\diver Y)
 =|A|^2-(\Delta v)^2+K_g|X|^2
 -\frac{|\nabla Q-d_0X|^2-d_0^2|X|^2}{2Q}.
\end{equation}
If $A$ has eigenvalues $\kappa_1,\kappa_2$, then $2A-(\Delta v)\mathrm{Id}$ has eigenvalues $\pm(\kappa_1-\kappa_2)$. Hence
\[
 (2A-(\Delta v)\mathrm{Id})^2=(2|A|^2-(\Delta v)^2)\mathrm{Id}.
\]
Since $\nabla Q=2AX+2\lambda^2vX$, Cauchy--Schwarz gives
\[
 |\nabla Q-d_0X|^2=|(2A-(\Delta v)\mathrm{Id})X+\lambda^2vX|^2
 \le Q\big(2|A|^2-(\Delta v)^2+\lambda^2|X|^2\big).
\]
Substitution in \eqref{eq:corrected} gives
\begin{equation}\label{eq:drift-lower}
 \Delta\log H-\diver Y\ge -|K_g|-\tfrac12\lambda^2-\frac{(\Delta v)^2}{2Q}.
\end{equation}
By Lemma~\ref{lem:quotient-regularity} we may take smooth $v_j\to v$ in $C^1\cap W^{2,2}$ and set $d_{0,j}=\Delta v_j+\lambda^2v_j$. On compact subsets of $\{H>0\}$, $Q_j\to Q$ uniformly with $\inf Q>0$. Hence $Y_j\to Y$ in $L^2$ and $(\Delta v_j)^2/Q_j\to(\Delta v)^2/Q$ in $L^1$, giving \eqref{eq:drift-lower} in distributions. By \eqref{eq:drift} and \eqref{eq:quotient-energy},
\[
 |Y|\le |d_0|/H\lesssim 1+|b_0|,\qquad |\Delta v|/H\lesssim\lambda+|b_0| .
\]

Extend $Y$ by zero and let $D=\diver_gY-C|b_0|_g^2$. For $C$ sufficiently large, \eqref{eq:drift-lower} gives $\Delta_g\log H\ge D-C\lambda^2$ on $\{H>0\}$. By symmetry and \eqref{eq:heat-gradient},
\[
 |P_s(\diver_gY)(x)|
 =\bigg|\int_M\langle\nabla_y q_s(x,y),Y(y)\rangle_g\,\dd V_g(y)\bigg|
 \lesssim s^{-1/2}P_{cs}(|Y|_g)(x).
\]
Integrating in $s$ and using \eqref{eq:heat-small} gives
\[
 \|R_tD\|_\infty\lesssim\|J_{ct}(1+|b_0|_g)\|_\infty+\|R_t(|b_0|_g^2)\|_\infty=o(1).
\]
For fixed small $\tau>0$, let $\psi=-R_\tau D$. Uniform convergence of the truncated integrals in \eqref{eq:heat-operators} gives $\psi\in C(M)$ and $\|\psi\|_\infty\lesssim1$. Since $\Delta_g\psi=D-P_\tau D$ and $\|P_\tau D\|_\infty\lesssim\|Y\|_1+\|b_0\|_2^2\lesssim1$, we obtain $\Delta_gL\ge-C'\lambda^2$ on $\{H>0\}$.

In an isothermal disk with $g=\rho|\dd x|^2$ and $\rho\approx1$ let $W=L+C_1\lambda^2|x|^2$ with $4C_1\ge C'\sup \rho$. Then $\Delta W\ge0$ on $\{H>0\}$. For each $j\ge1$, $\max\{W,-j\}$ is subharmonic there and equals $-j$ near each zero of $H$ by continuity of $e^W$. The decreasing limit $W$ is subharmonic or identically $-\infty$ \cite[\S3.7]{AG}. The latter case propagates to overlapping disks by local integrability of subharmonic functions, forcing $u\equiv0$ by connectedness. Thus $L\in L^1(M)$ and the lower bound in \eqref{eq:lap} holds on $M$. In particular $\Delta_g L$ is a finite signed measure.

To compute the mass at a zero of $u$, center the coordinates there. For $D_{4r}$ in the chart and $r^2(\lambda^2+|a|)\le1$,
\begin{equation}\label{eq:order-comparison}
 \sup_{D_r}|u|\lesssim r\sup_{D_r}H\lesssim\|H\|_{L^2(D_{2r})}\lesssim\sup_{D_{4r}}|u|.
\end{equation}
Since $v(0)=0$ and $\phi\approx1$, integration along radii gives the first bound. For $x\in D_r$, the sub-mean inequality for $e^{2W}$ on $D_r(x)$ gives $r^2H(x)^2\lesssim\int_{D_{2r}}H^2\,\dd y$ since $e^{2W}\approx H^2$ there \cite[\S\S3.4--3.5]{AG}. For the last bound let $\eta\in C_c^\infty(D_{4r})$ equal one on $D_{2r}$ with $|\nabla\eta|\lesssim r^{-1}$. Using $\eta^2v$ as the test function in \eqref{eq:ground-div} gives the Caccioppoli estimate \cite[\S8.6]{GT}
\[
 \int_{D_{2r}}H^2\,\dd x\lesssim (r^{-2}+\lambda^2+|a|)\int_{D_{4r}}v^2\,\dd x\lesssim\sup_{D_{4r}}|u|^2 .
\]

Let $F=W-\beta\log|x|$ for $\beta\ge0$. Since $\Delta W=\Delta_gL+4C_1\lambda^2\,\dd x\ge0$ and $\Delta\log|x|=2\pi\delta_0$,
\[
 (\Delta_gL)(\{0\})\ge 2\pi\beta
 \quad\Longleftrightarrow\quad
 \Delta F=\Delta W-2\pi\beta\delta_0\ge0
\]
in distributions on the disk. If $\Delta F\ge0$, the subharmonic representative of $F$ agrees with $F$ off zero and is bounded above near zero \cite[\S4.3]{AG}. Conversely, such a bound lets us extend $F$ from the punctured disk by $F(0)=\limsup_{x\to0}F(x)$ \cite[\S5.2]{AG}. This extension is subharmonic and has the same distributional Laplacian. Since $W=\log H+O(1)$, \eqref{eq:order-comparison} gives
\[
 (\Delta_gL)(\{0\})\ge 2\pi\beta
 \ \Longleftrightarrow\ \sup_{D_r}H=O(r^\beta)
 \ \Longleftrightarrow\ \sup_{D_r}|u|=O(r^{\beta+1}).
\]
Taking the supremum over $\beta\ge0$ gives \eqref{eq:lap} by \eqref{eq:singular} and local comparability of distances.
\end{proof}

\subsection{Reduction to two estimates}
To normalize the logarithmic energy at frequency $\lambda$, let
\begin{equation}\label{eq:f}
 f=\frac{L-\tavg{L}}{\lambda},\qquad \mu=\Delta_g f .
\end{equation}
Let $|\mu|$ denote the total variation of $\mu$. By \eqref{eq:lap} in Proposition~\ref{prop:log} and $\mu(M)=0$,
\begin{equation}\label{eq:measure-difference}
 \mu\ge-C\lambda\,\dd V_g,\qquad |\mu|(M)\lesssim\lambda .
\end{equation}
Fix an integer $k\ge2$. By \eqref{eq:singular}, \eqref{eq:lap} and \eqref{eq:f}, each $z\in Z_k$ contributes at least $2\pi(k-1)/\lambda$ to $\mu$. Hence $n=\#Z_k$ is finite and
\begin{equation}\label{eq:complement}
 \frac{2\pi(k-1)n}{\lambda}\le\mu(Z_k)=-\mu(M\setminus Z_k).
\end{equation}
The total variation bound \eqref{eq:measure-difference} gives only $n\lesssim\lambda^2/k$. By \eqref{eq:complement}, it suffices to prove $-\mu(M\setminus Z_k)\lesssim\sqrt n$ when $n\ge1$.

Fix a finite cover of $M$ by open sets $\Omega\Subset\Omega'$ with isothermal coordinates near $\overline{\Omega'}$, $g=\rho|\dd x|^2$ and $1/2\le \rho\le2$ on $\Omega'$, and a smooth nonnegative partition of unity subordinate to the $\Omega$. Choose $0<r_0\le1$ so the Euclidean $9r_0$-neighborhood of each $\Omega$ lies in $\Omega'$. For smooth $\varphi$ the Euclidean and Riemannian derivatives satisfy
\begin{equation}\label{eq:coordinates}
 \dd V_g=\rho\,\dd x,\quad \nabla_g\varphi=\rho^{-1}\nabla\varphi,\quad
 |\nabla_g\varphi|_g=\rho^{-1/2}|\nabla\varphi|,\quad
 \Delta_g\varphi\,\dd V_g=\Delta\varphi\,\dd x .
\end{equation}
Thus for $\xi\in C_c^\infty(\Omega')$ we have, by \eqref{eq:measure-difference} and \eqref{eq:coordinates},
\begin{align}
 \langle\Delta_g f,\xi\rangle&=\int_{\Omega'} f\Delta\xi\,\dd x=\langle\Delta f,\xi\rangle ,\label{eq:chart-pairing}\\
 \Delta f&\ge-C\lambda \rho\ge-2C\lambda .\label{eq:lower}
\end{align}
On disks of radius $r$, \eqref{eq:lower} allows negative mass of order $\lambda r^2$. We need a bound of order $r$ after averaging over centers. Let
\begin{equation}\label{eq:exponents}
 \alpha=1/25,\qquad q=2-\alpha .
\end{equation}
By \eqref{eq:measure-difference} and \eqref{eq:chart-pairing}, $\Delta f$ is a finite measure. Thus $f\in W^{1,q}(M)$ by Riesz decomposition \cite[\S\S4.3--4.4]{AG} and $|x|^{-1}\in L^q_{\rm loc}(\mathbb R^2)$.
For $0<r\le r_0$ and $D_{8r}(y)\subset \Omega'$ let
\begin{equation}\label{eq:Ar}
 \mathcal A_r(y)=1+r^{-2/q}\|\nabla f\|_{L^q(D_{8r}(y))}.
\end{equation}

\begin{proposition}\label{prop:direct}
For $r,y$ as in \eqref{eq:Ar} and $0\le\chi\in C_c^\infty(D_1)$,
\begin{equation}\label{eq:direct}
 -\langle\Delta f,\chi((\cdot-y)/r)\rangle
 \lesssim r \mathcal A_r(y)^{q-1}\|\Delta\chi\|_\infty .
\end{equation}
\end{proposition}

\begin{proposition}\label{prop:grad}
For all sufficiently large $\lambda$ we have
\begin{equation}\label{eq:grad}
 \|\nabla_g f\|_{L^q(M)}\lesssim1 .
\end{equation}
\end{proposition}

\begin{proof}[Proof of Theorem~\ref{thm:count}]
Assume $n\ge1$. For bounded $\lambda$, \eqref{eq:measure-difference} gives $|\mu|(M)\lesssim1\le\sqrt n$. Hence we may assume \eqref{eq:grad}.

Fix $0<r\le r_0$. Let $0\le\xi\in C_c^\infty(\Omega)$ satisfy $r^m\|D^m\xi\|_\infty\le C$ for $m=0,1,2$, and let $V_r$ be the Euclidean $r$-neighborhood of $\supp\xi$. Then $D_{8r}(y)\subset \Omega'$ for $y\in V_r$. By \eqref{eq:coordinates}, \eqref{eq:Ar}, Fubini's theorem \cite[Ch.~6, Theorem~3.3]{SS} and \eqref{eq:grad},
\begin{equation}\label{eq:Ar-integral}
 \int_{V_r}\mathcal A_r(y)^q\,\dd y
 \lesssim 1+r^{-2}\int_{\Omega'}|\nabla f(x)|^q\,|V_r\cap D_{8r}(x)|\,\dd x
 \lesssim 1 .
\end{equation}
Let $\eta\in C_c^\infty(D_1)$ be a nonnegative probability density and let $\eta_r=r^{-2}\eta(\cdot/r)$. Extend $\xi$ by zero and for $y\in V_r$ let $\chi_y(X)=\eta(X)\xi(y+rX)$ on $\mathbb R^2$. Then $\chi_y\ge0$ and $\|\Delta\chi_y\|_\infty\lesssim1$. Since $\int_{V_r}\eta_r(x-y)\,\dd y=1$ on $\supp\xi$ and $|\mu|$ is finite, Fubini's theorem, \eqref{eq:chart-pairing} and \eqref{eq:direct} give
\begin{equation}\label{eq:fixed-scale}
 -\int\xi\,\dd\mu
 =-r^{-2}\int_{V_r}\langle\Delta f,\chi_y((\cdot-y)/r)\rangle\,\dd y
 \lesssim r^{-1}\int_{V_r}\mathcal A_r(y)^{q-1}\,\dd y
 \lesssim r^{-1}|V_r|^{1/q},
\end{equation}
where we used \eqref{eq:exponents}, H\"older's inequality and \eqref{eq:Ar-integral}.

To apply \eqref{eq:fixed-scale} off $Z_k$, split at the scale $nr^2\approx1$. Let $\zeta$ be the partition cutoff for $\Omega$. In coordinates let $E=Z_k\cap \Omega'$ and let $d(x)$ be the Euclidean distance to $E$, with $d\equiv\infty$ if $E=\varnothing$. Let
\begin{equation}\label{eq:dyadic-cutoff}
 F_r=\eta_r*\mathbf1_{\{d>3r\}},\qquad R=r_0/\sqrt n .
\end{equation}
Then $0\le F_r\le1$, and $\|D^mF_r\|_\infty\le\|D^m\eta_r\|_1\lesssim r^{-m}$ by differentiation of the convolution \cite[\S C.5]{Evans}. Since $F_r=0$ for $d\le2r$ and $F_r=1$ for $d\ge4r$,
\[
 F_{r/2}-F_r\ge0,\qquad \supp(F_{r/2}-F_r)\subset\{r\le d\le4r\}.
\]
Thus \eqref{eq:fixed-scale} applies to $\zeta F_R$ at radius $R$ and to $\zeta(F_{r/2}-F_r)$ at radius $r$. In the first case $|V_R|\lesssim1$. In the second, $V_r\subset\bigcup_{z\in E}D_{5r}(z)$, so $|V_r|\lesssim nr^2$.

Let $r_j=2^{-j}R$. By \eqref{eq:dyadic-cutoff}, $F_{r_j}$ increases pointwise to $\mathbf1_{\mathbb R^2\setminus E}$. Since $q<2$ by \eqref{eq:exponents}, \eqref{eq:fixed-scale}, telescoping from $F_R$ and dominated convergence for $|\mu|$ give
\[
 -\int_{M\setminus Z_k}\zeta\,\dd\mu
 \lesssim R^{-1}+n^{1/q}\sum_{j\ge0}r_j^{2/q-1}
 \lesssim R^{-1}+n^{1/q}R^{2/q-1}\lesssim\sqrt n .
\]
Summing over the charts gives $-\mu(M\setminus Z_k)\lesssim\sqrt n$. Since $k-1\ge k/2$, \eqref{eq:complement} yields $kn\lesssim\lambda\sqrt n$, proving \eqref{eq:count}.
\end{proof}

\section{Subharmonic approximation}\label{sec:local}

To prove \eqref{eq:direct}, we approximate $f$ from \eqref{eq:f} in $L^1$ on each disk by a subharmonic function.
Let $\alpha,q$ be as in \eqref{eq:exponents} and fix $r,y$ as in \eqref{eq:Ar}. For subharmonic $h$ on $D_2$ and $0\le\chi\in C_c^\infty(D_1)$, the change of variables $x=y+rX$ and $\Delta h\ge0$ give
\begin{equation}\label{local:testing}
 -\langle\Delta f,\chi((\cdot-y)/r)\rangle
 \le\int_{D_1}(h(X)-f(y+rX))\Delta\chi(X)\,\dd X
 \le\|h-f(y+r\,\cdot)\|_{L^1(D_1)}\|\Delta\chi\|_\infty .
\end{equation}
Our approach to subharmonic approximation is inspired by OpenAI \cite[Theorem~2.2 and Lemmas~2.3--2.4]{OAI}.

To apply \eqref{local:testing}, rescale \eqref{eq:drift} on $D_{8r}(y)$. With $\rho$ as in \eqref{eq:coordinates}, let
\begin{equation}\label{eq:rescaled-data}
 \ell=\lambda r,\qquad U(X)=v(y+rX),\qquad \rho_r(X)=\rho(y+rX)\qquad (X\in D_8).
\end{equation}
In the variable $X$ let $b_r(X)=r\rho_r(X)b_0(y+rX)$ in coordinates, $a_r=r^2\rho_r a$ and $\mathcal P=\Delta+\ell^2\rho_r+b_r\cdot\nabla-a_r$. By \eqref{eq:drift} and \eqref{eq:rescaled-data},
\begin{equation}\label{local:pde}
 \mathcal P U=0,\qquad
 |b_r(X)|\lesssim r|b_0(y+rX)|_g,\quad |a_r(X)|\lesssim r^2 .
\end{equation}
Shrinking $r_0$ if necessary, let
\begin{equation}\label{eq:metric-error}
 \eta=\|\nabla_X\rho_r\|_{L^\infty(D_8)}=r\|\nabla \rho\|_{L^\infty(D_{8r}(y))}\lesssim r,\qquad \eta\le1 .
\end{equation}
With $L,\psi$ from Proposition~\ref{prop:log}, let
\begin{equation}\label{eq:rescale}
 L_U(X)=L(y+rX)+\log r
 =\tfrac12\log\big(\rho_r^{-1}|\nabla U|^2+\ell^2U^2\big)-\psi(y+rX).
\end{equation}
The equality follows from \eqref{eq:quotient-energy}, \eqref{eq:coordinates} and \eqref{eq:rescaled-data}. Since $\psi$ is bounded, \eqref{eq:lap} and \eqref{eq:rescale} give
\begin{equation}\label{eq:properties}
 e^{L_U}\approx|\nabla U|+\ell|U|,\qquad
 \Delta L_U\ge-C\ell^2 .
\end{equation}
By Lemma~\ref{lem:quotient-regularity} and Proposition~\ref{prop:log}, $e^{L_U}$ is continuous and $L_U+C\ell^2|X|^2$ is subharmonic, with $L_U=-\infty$ where $U=\nabla U=0$.

To remove a slope $b\in\mathbb R^2$ without changing the Laplacian, let
\begin{equation}\label{eq:affine}
 c_r(y)=\av{f}{D_{2r}(y)},\qquad
 \widetilde f(X)=\frac{f(y+rX)-c_r(y)}{r}-b\cdot X .
\end{equation}
Thus $\av{\widetilde f}{D_2}=0$ and $\nabla_X\widetilde f(X)=(\nabla f)(y+rX)-b$.

\begin{proposition}\label{prop:local}
Let $\ell\ge1$ and
\begin{equation}\label{local:parameters}
 t\ge\eta+\ell^{-1/2}(1+|b|),\qquad S=t+|b|\ge1 .
\end{equation}
If for some $C_0>0$
\begin{equation}\label{eq:R}
 \|\widetilde f(\cdot+z)-\widetilde f\|_{L^q(D_4)}
 \le C_0 t |z|^{4/5}\qquad (|z|\le4),
\end{equation}
then there is a continuous subharmonic $h$ on $D_2$ with
\begin{equation}\label{eq:near}
 \|\widetilde f-h\|_{L^1(D_2)}\lesssim_{C_0} t S^{-\alpha}.
\end{equation}
\end{proposition}

\begin{proof}[Proof of Proposition~\ref{prop:direct}]
If $\ell<1$, \eqref{eq:lower} and \eqref{eq:rescaled-data} give
\[
 -\langle\Delta f,\chi((\cdot-y)/r)\rangle
 \lesssim\lambda r^2\int\chi\lesssim r\|\Delta\chi\|_\infty
\]
since $4\int\chi=\int|X|^2\Delta\chi$.
If $\ell\ge1$, take $b=0$ and $t=2\mathcal A_r(y)$ in Proposition~\ref{prop:local}. Then \eqref{local:parameters} holds by \eqref{eq:metric-error}. For $|z|\le4$, integration along segments, \eqref{eq:affine} and \eqref{eq:Ar} give
\[
 \|\widetilde f(\cdot+z)-\widetilde f\|_{L^q(D_4)}
 \le |z|\|\nabla_X\widetilde f\|_{L^q(D_8)}
 =|z|(\mathcal A_r(y)-1)\lesssim t|z|^{4/5}.
\]
Let $h$ be as in \eqref{eq:near} and apply \eqref{local:testing} to $c_r(y)+rh$. By \eqref{eq:affine}, \eqref{eq:near} and $1-\alpha=q-1$ in \eqref{eq:exponents}, this gives \eqref{eq:direct}.
\end{proof}

\subsection{A maximum estimate with harmonic weights}
We improve the $O(\ell^2R^2)$ error from \eqref{eq:properties} on disks of radius $R$ by subtracting a harmonic weight with large gradient. To control the lower order terms we need smallness against $|X-Y|^{-1}$. For $0<d=d_g(x,x')\lesssim r$, the Gaussian lower bound \cite[Corollary~5.3.5]{Hsu} with time rescaled gives $q_s(x,x')\gtrsim s^{-1}$ for $d^2\le s\le2d^2$. Thus $\int_0^{Cr^2}s^{-1/2}q_s(x,x')\,\dd s\gtrsim d^{-1}$. Rescaling and using \eqref{eq:heat-operators}, \eqref{eq:heat-small} and \eqref{local:pde} gives
\begin{equation}\label{eq:small}
 \sup_{Y\in D_8}\int_{D_8}\frac{|b_r(X)|+|a_r(X)|}{|X-Y|}\,\dd X
 \lesssim\|J_{Cr^2}(|b_0|_g)\|_\infty+r^2=o(1)\qquad(r\downarrow0).
\end{equation}

\begin{lemma}\label{lem:kernel}
Let $P,C_1>0$, $0\le c\le C_1P^2$ and $w\in C_c^1(\mathbb R^2)\cap W^{2,2}(\mathbb R^2)$. For $Y\in\mathbb R^2$,
\begin{equation}\label{eq:kernel}
 (|\nabla w|+P|w|)(Y)\lesssim_{C_1}
 \int_{\mathbb R^2}\frac{e^{P(Y_1-X_1)}}{|X-Y|}|(\Delta+c)w(X)|\,\dd X .
\end{equation}
\end{lemma}
\begin{proof}
To remove the exponential weight, first scale to $P=1$, $0\le c\le C_1$. For smooth $w$ let $z=e^{-X_1}w$. The Fourier multipliers recovering $(z,\nabla z)$ from $e^{-X_1}(\Delta+c)w=(\Delta+2\partial_1+1+c)z$ are
\[
 \frac{(1,i\xi_1,i\xi_2)}{1+c-|\xi|^2+2i\xi_1}.
\]
The denominator vanishes only at $(0,\pm\sqrt{1+c})$. Its real and imaginary parts have linearly independent gradients there, so its modulus is locally comparable to the distance to the nearer point. On annuli of radius $s\ll1$ about either point or $s\gg1$ about the origin, derivatives of order $j\le2$ of the multipliers are $O_{C_1}(s^{-1-j})$. Use a smooth dyadic partition as in \cite[Ch.~VI, \S4.4.1]{Stein}, taking $s=1$ on the remaining compact region. By rescaling and two integrations by parts, the inverse transform of each piece is $O(s(1+s|X|)^{-2})$. Their absolute sum is bounded by
\[
 C\sum_{s\in 2^{\mathbb Z}}s(1+s|X|)^{-2}\lesssim |X|^{-1}.
\]
This bound justifies summation in distributions. Fourier inversion and $e^{-X_1}\nabla w=\nabla z+(z,0)$ give \eqref{eq:kernel}.

For general $w$ and $\varepsilon>0$, let $\theta_\varepsilon$ be a standard mollifier and replace $z$ by $\theta_\varepsilon*z$. The conjugated operator commutes with convolution and $|\cdot|^{-1}*\theta_\varepsilon\lesssim|\cdot|^{-1}$. If the integral in \eqref{eq:kernel} is finite, pass to the limit by $C^1$ convergence and dominated convergence.
\end{proof}

\begin{lemma}\label{lem:flux}
Let $D_R(X_*)\Subset D_8$ with $0<R\le1$. Translate the coordinates so that $X_*=0$, keeping the notation for the translated functions. Let $\mathcal H$ be harmonic near $\overline D_R$ with
\begin{equation}\label{eq:weightpar}
 P=|\nabla\mathcal H(0)|\ge\ell\ge1,\qquad
 A=\eta+P^{-1}\|D^2\mathcal H\|_{L^\infty(D_R)} .
\end{equation}
If $AR\ll1$, then
\begin{equation}\label{eq:flux}
 \max_{\overline D_R}(L_U-\mathcal H)
 \le\max_{\partial D_R}(L_U-\mathcal H)
 +C\log(2+\ell R)+C\frac{\ell^2 A}{P}R^2 .
\end{equation}
\end{lemma}
\begin{proof}
To absorb the error from freezing the coefficients, let $\gamma=C_*\ell^2 A/P$ for large $C_*$ and let $\varphi(X)=-\mathcal H(X)+\gamma|X|^2$. For $w$ as in Lemma~\ref{lem:kernel} supported in $D_R$, let
\[
 M_w=\|e^\varphi(|\nabla w|+P|w|)\|_\infty .
\]
We first prove
\begin{equation}\label{eq:weighted-kernel}
 M_w\lesssim\sup_{Y\in D_R}\int_{D_R}
 \frac{e^{\varphi(X)}|\mathcal P w(X)|}{|X-Y|}\,\dd X .
\end{equation}
To reduce to the linear weight in \eqref{eq:kernel}, fix $Y\in D_R$ and let $F(X)=\mathcal H(X)-2\gamma Y\cdot X$ with harmonic conjugate $F^\perp$ \cite[Theorem~4-11]{Spivak}. Let $\Psi=(F,F^\perp)/P$ and $J=\det D\Psi$. Then
\[
 D\Psi (D\Psi)^T=J\,\mathrm{Id},\qquad J=|\nabla F|^2/P^2\approx1,\qquad |\nabla J|\lesssim A .
\]
Indeed, by \eqref{eq:weightpar}, $D\Psi$ differs from a fixed rotation by $O(AR+\gamma R/P)\ll1$ since $\ell\le P$. Hence $\Psi$ is bi-Lipschitz.

Apply \eqref{eq:kernel} at $\Psi(Y)$ to $w\circ\Psi^{-1}$ extended by zero, with $c=\ell^2\rho_r(Y)/J(Y)\lesssim P^2$. As $\Delta\Psi=0$, $\Delta(w\circ\Psi^{-1})\circ\Psi=J^{-1}\Delta w$. Multiplying by $e^{\varphi(Y)}$, changing variables and using
\[
 \varphi(Y)+F(Y)-F(X)=\varphi(X)-\gamma|X-Y|^2
\]
gives
\[
 e^{\varphi(Y)}(|\nabla w|+P|w|)(Y)
 \lesssim\int_{D_R} e^{\varphi(X)-\gamma|X-Y|^2}
 \frac{|(\Delta+cJ)w(X)|}{|X-Y|}\,\dd X .
\]
In replacing $\Delta+cJ$ by $\mathcal P$ from \eqref{local:pde}, the terms with $b_r,a_r$ contribute $o(1)M_w$ by \eqref{eq:small} and $P\ge1$. By \eqref{eq:metric-error} and \eqref{eq:weightpar}, $|cJ(X)-\ell^2\rho_r(X)|\lesssim\ell^2 A|X-Y|$. Thus the remaining error vanishes for $A=0$ and otherwise is bounded by
\[
 CM_w\frac{\ell^2 A}{P}\int_{\mathbb R^2}e^{-\gamma|X-Y|^2}\,\dd X\lesssim M_w/C_*.
\]
Fix $C_*$ sufficiently large, then take $AR$ and $r_0$ sufficiently small. Taking the supremum in $Y$ and absorbing both errors proves \eqref{eq:weighted-kernel}.

Let $h=L_U-\mathcal H$, $M=\max_{\overline D_R} h$ and $m=\max_{\partial D_R}h$. By \eqref{eq:properties} and the maximum principle \cite[\S3.1]{AG} for $h+C\ell^2|X|^2$, $M\le m+C\ell^2R^2$. This proves \eqref{eq:flux} if $\ell R\le2$. Otherwise let $d=\ell^{-1}$ and $s=R-|X|$. On $0<s<d$, $\Delta s\le0$ and $\Delta(s(2d-s))\le-2$. Comparison with the resulting supersolution at $s=0,d$ gives
\[
 h\le m+(s/d)(M-m)+C\ell^2s(2d-s)
 \le (M+m)/2+C\qquad(0<s\le d/2).
\]
Let $\chi$ be a smooth cutoff equal to zero for $s\le d/4$ and one for $s\ge d/2$, with $|D^j\chi|\lesssim\ell^j$ for $j=1,2$. By \eqref{local:pde} and \eqref{eq:properties},
\[
 e^\varphi|\mathcal P(\chi U)|
 =e^\varphi|2\nabla\chi\cdot\nabla U+(\Delta\chi+b_r\cdot\nabla\chi)U|
 \lesssim (\ell+|b_r|)e^{\gamma R^2+(M+m)/2}.
\]
For $s\ge d/2$, $e^h\lesssim e^\varphi(|\nabla(\chi U)|+P|\chi U|)$ since $P\ge\ell$. Combining both regions by \eqref{eq:weighted-kernel}, \eqref{eq:small} and $\int_{D_R}|X-Y|^{-1}\,\dd X\lesssim R$ yields
\[
 e^M\lesssim(1+\ell R)e^{\gamma R^2+(M+m)/2}.
\]
Taking logarithms proves \eqref{eq:flux}.
\end{proof}

\subsection{A mean value inequality at one radius}
Under the assumptions of Proposition~\ref{prop:local}, let $W=\widetilde f/t$. By \eqref{eq:affine} and \eqref{eq:R},
\[
 \|W\|_{L^1(D_2)}
 \le |D_2|^{-1}\int_{D_2}\int_{D_2}|W(X)-W(Y)|\,\dd Y\,\dd X
 \lesssim\int_{D_4}|z|^{4/5}\,\dd z\lesssim1 ,
\]
using $z=Y-X$ and H\"older's inequality. Cover $D_4$ by finitely many translates of $D_2$ and apply \eqref{eq:R} to obtain
\begin{equation}\label{eq:mean}
 \|W\|_{L^1(D_4)}\lesssim1 .
\end{equation}

For bounded $S$, take $h=0$ in \eqref{eq:near}. For large $S$, match the translation error in \eqref{eq:R} to the gain in \eqref{eq:near} by taking
\begin{equation}\label{eq:delta}
 \delta=S^{-1/20},\qquad \delta^{4/5}=S^{-\alpha}.
\end{equation}

\begin{lemma}\label{lem:mean}
For sufficiently large $S$ there is a function $m\in C(D_{5/2})$ satisfying
\begin{align}
 \|m-W\|_{L^1(D_{5/2})}&\lesssim\delta^{4/5},\label{local:approx}\\
 m(X_0)&\le\av{m}{\partial D_\delta(X_0)}+2\delta^3
 \qquad(X_0\in D_2).\label{local:mean}
\end{align}
\end{lemma}

\begin{proof}[Proof of Proposition~\ref{prop:local}]
To convert \eqref{local:mean} into a Laplacian bound, average $m$ against the Green function of $D_\delta$. Let
\begin{equation}\label{local:green}
 K_\delta(X)=\frac{2}{\pi\delta^2}\left(\log\frac\delta{|X|}\right)_+,
 \qquad G(X)=(K_\delta*m)(X)+2\delta|X|^2 .
\end{equation}
Polar integration gives $\int K_\delta=1$. Let $\nu_\delta$ be normalized arclength on $\partial D_\delta$. By $\Delta\log|X|=2\pi\delta_0$ and the jump $2/(\pi\delta^3)$ of the radial derivative at $\delta$, $\Delta K_\delta=4\delta^{-2}(\nu_\delta-\delta_0)$. Hence \eqref{local:mean} gives
\[
 \Delta G=4\delta^{-2}(\nu_\delta*m-m)+8\delta\ge0\quad\text{in }D_2 .
\]
Hence $G$ is continuous and subharmonic. Since $K_\delta$ is supported in $\overline D_\delta$, \eqref{local:green}, \eqref{local:approx} and \eqref{eq:R} give
\[
 \|G-W\|_{L^1(D_2)}
 \le\|m-W\|_{L^1(D_{5/2})}
 +\sup_{|z|\le\delta}\|W(\cdot+z)-W\|_{L^1(D_2)}+C\delta
 \lesssim\delta^{4/5}.
\]
Taking $h=tG$ gives \eqref{eq:near} by \eqref{eq:delta}.
\end{proof}

\subsection{Proof of Lemma~\ref{lem:mean}}
To apply Lemma~\ref{lem:flux} to $W$, let $T=\ell t$ and $B=\ell b$. By \eqref{eq:f}, \eqref{eq:rescale}, \eqref{eq:affine} and \eqref{local:parameters},
\begin{equation}\label{eq:tilt}
 TW=L_U-\av{L_U}{D_2}-B\cdot X,\qquad
 T\ge\max\{\sqrt\ell,S/2\},\qquad T+|B|=\ell S .
\end{equation}

\begin{lemma}\label{lem:maxima}
For fixed $C_1\ge1$ and sufficiently large $S$,
\begin{equation}\label{local:osc}
 \left\|\max_{|v|\le C_1\delta}W(\cdot+v)-W\right\|_{L^q(D_{7/2})}
 \lesssim_{C_1}\delta^{4/5},\qquad
 \sup_{\overline D_3}W\lesssim\delta^{-2}.
\end{equation}
\end{lemma}
\begin{proof}
Let $d=C_1\delta\le1/2$ and $X\in D_{7/2}$. Apply \eqref{eq:flux} on $D_d(X)$ with a linear function of slope $B$ if $|B|\ge\ell$, and of any slope of length $\ell$ otherwise. In the latter case $t\ge S-1$, so changing the slope costs $O(d/t)=O(d/S)$ after division by $T$. Since $\eta\le t$ by \eqref{local:parameters}, \eqref{eq:tilt} gives
\begin{equation}\label{local:circle}
 \max_{|v|\le d}W(X+v)-\max_{|v|=d}W(X+v)
 \lesssim T^{-1}\log(2+\ell)+d^2+d/S\lesssim d^2
\end{equation}
by \eqref{eq:delta} and $\ell\le T^2$.

To estimate the circle maximum using \eqref{eq:R}, subdivide the circle dyadically. For integers $n\ge0$, $0\le k<2^n$ let
\[
 \theta_{n,k}=2\pi k/2^n,\qquad W_{n,k}(X)=W(X+d(\cos\theta_{n,k},\sin\theta_{n,k})).
\]
With $L^q$ norms on $D_{7/2}$, \eqref{eq:R} bounds each difference between successive grids by $C(d\,2^{-n})^{4/5}$ since $D_{7/2}+D_{1/2}\subset D_4$. Thus
\[
 \left\|\max_{0\le k<2^n}|W_{n,k}-W_{n-1,\lfloor k/2\rfloor}|\right\|_q
 \lesssim 2^{n/q}(d\,2^{-n})^{4/5}\qquad(n\ge1).
\]
Since $4/5>1/q$ by \eqref{eq:exponents}, telescoping from $\|W_{0,0}-W\|_q\lesssim d^{4/5}$ gives $\|\sup_{n,k} W_{n,k}-W\|_q\lesssim d^{4/5}$. The supremum is the circle maximum by continuity of $e^W$ in \eqref{eq:tilt}. Together with \eqref{local:circle}, this proves the first bound in \eqref{local:osc}. For the second, take $C_1=1$, average $W(Y)\le\max_{|v|\le\delta}W(X+v)$ over $D_\delta(Y)$ for $Y\in\overline D_3$ and use \eqref{eq:mean}.
\end{proof}

\begin{proof}[Proof of Lemma~\ref{lem:mean}]
To apply \eqref{eq:flux} we need a gradient of size at least $\ell$ at contact. We vary a translation $z$ with a linear term canceling $B$ and a quadratic term forcing $|z|=\delta$. To keep the displacement $O(\delta)$ under the $O(\delta^{-2})$ bound \eqref{local:osc} of Lemma~\ref{lem:maxima}, let
\begin{equation}\label{local:penalty-scale}
 K=\delta^{-4},\qquad c(z)=B\cdot z/T-\delta|z|^2/2 .
\end{equation}
Let $z_*$ maximize $c$ on $\overline D_\delta$. For $X\in D_{5/2}$ let
\begin{equation}\label{local:penalty}
 m(X)=\max_{Y\in\overline D_3,\ |z|\le\delta}
 \big\{W(Y)-K|Y-X-z+z_*|^2+c(z)-c(z_*)\big\}.
\end{equation}
The maximum exists by upper semicontinuity. Taking $z=z_*$ and either $Y=X$ or averaging over $Y\in D_\delta(X)$ gives $m\ge W$ and $m\ge-C\delta^{-2}$ by \eqref{eq:mean} and \eqref{local:penalty-scale}. For every maximizing pair, \eqref{local:osc} implies
\begin{equation}\label{local:displacement}
 K|Y-X-z+z_*|^2\le W(Y)-m(X)\lesssim\delta^{-2},\qquad |Y-X|\lesssim\delta .
\end{equation}
Hence \eqref{local:approx} follows from \eqref{local:osc} with $C_1$ sufficiently large. Also $m(X)+K|X|^2$ is finite and convex as a supremum of affine functions, hence continuous.

Suppose \eqref{local:mean} fails at $X_0$. Let $D=D_\delta(X_0)$ and let $H_0$ be harmonic on $D$ with boundary values $m$. Then $m(X_0)-H_0(X_0)>2\delta^3$ by the mean value property. Thus $m-H_0+\delta|\cdot-X_0|^2$ attains its maximum at some $X\in D$. Since $m+K|\cdot-X_0|^2$ is subharmonic, comparison with $H_0+K\delta^2$ gives
\[
 \delta^3<m(X)-H_0(X)\le K(\delta^2-|X-X_0|^2).
\]
Let $s=\delta^6/4$. Then $\dist(X,\partial D)\ge2s$ by \eqref{local:penalty-scale}. On $D_s$ let
\[
 \mathcal H(\xi)=B\cdot\xi+T\big(H_0(X+\xi)-H_0(X)-2\delta(X-X_0)\cdot\xi\big).
\]
Maximality at $X$ gives
\[
 B\cdot\xi+T\big(m(X+\xi)-m(X)\big)\le\mathcal H(\xi)-T\delta|\xi|^2 .
\]
Fix a maximizing pair $(Y,z)$ in \eqref{local:penalty} at $X$ and let $w=Y-X-z+z_*$. Then $L_U(Y)>-\infty$ and $Y+D_s\subset D_3$ for large $S$ by \eqref{eq:tilt} and \eqref{local:displacement}. At $X+\xi$ use the competitors $(Y+\xi,z)$, $(Y,z)$ and $(Y,z-\xi)$ in \eqref{local:penalty}. The first preserves $w$ and the second replaces it by $w-\xi$. The third preserves $w$ and changes $c$ by
\[
 c(z-\xi)-c(z)=-B\cdot\xi/T+\delta z\cdot\xi-\delta|\xi|^2/2 .
\]
Combining the three lower bounds for $m(X+\xi)-m(X)$ with the upper bound above and \eqref{eq:tilt} gives
\begin{align}
 L_U(Y+\xi)-L_U(Y)&\le\mathcal H(\xi)-T\delta|\xi|^2,\label{eq:touch}\\
 \mathcal H(\xi)&\ge (B+2TKw)\cdot\xi-TK|\xi|^2,\label{local:fixed}\\
 \mathcal H(\xi)&\ge T\delta\big(z\cdot\xi+|\xi|^2/2\big)
 \qquad(|z-\xi|\le\delta).\label{local:move}
\end{align}
If $|z|<\delta$, averaging \eqref{local:move} over a small circle contradicts $\mathcal H(0)=0$. Hence $|z|=\delta$. Taking $\xi=\tau z$ in \eqref{local:move} and letting $\tau\downarrow0$ gives $\nabla\mathcal H(0)\cdot z\ge T\delta|z|^2$. Let $P=|\nabla\mathcal H(0)|$. Then
\begin{equation}\label{local:contact}
 P\ge T\delta^2,\qquad
 |\nabla\mathcal H(0)-B|=2TK|w|\lesssim T\delta^{-3},
\end{equation}
where \eqref{local:fixed} gives equality of gradients at zero and \eqref{local:penalty-scale}, \eqref{local:displacement} bound $K|w|$. By \eqref{local:fixed}, the harmonic function $\mathcal H(\xi)-\nabla\mathcal H(0)\cdot\xi+TKs^2$ is nonnegative on $D_s$ with mean $TKs^2$. The interior derivative estimate \cite[\S2.2.3, Theorem~7]{Evans} therefore gives $\|D^2\mathcal H\|_{L^\infty(D_{s/2})}\lesssim TK$.

By \eqref{eq:metric-error}, \eqref{eq:delta}, \eqref{eq:tilt} and \eqref{local:penalty-scale}, the bounds in \eqref{local:contact} give
\begin{equation}\label{local:contact-scale}
 \ell S=T+|B|\lesssim\delta^{-5}P,\qquad
 \ell/P\lesssim\delta^{15},\qquad
 \eta+P^{-1}\|D^2\mathcal H\|_{L^\infty(D_{s/2})}\lesssim\delta^{-6}.
\end{equation}
Let $R=\delta^7<s/2$ and let $A$ be as in \eqref{eq:weightpar}. Then $P\ge\ell$ and $AR\lesssim\delta$ by \eqref{local:contact-scale}. Apply \eqref{eq:flux} on $D_R(Y)$ with weight $\mathcal H(\cdot-Y)$. Comparing the center with the boundary in \eqref{eq:touch} gives
\[
 T\delta R^2\lesssim\log(2+\ell R)+\ell^2 AR^2/P .
\]
Divide by $TR^2$. Use $T=\ell t\ge\max\{\sqrt\ell,\delta^{-20}/2\}$ from \eqref{eq:delta} and \eqref{eq:tilt}, and $A\lesssim\eta+T\delta^{-4}/P$ by \eqref{eq:weightpar} and \eqref{local:penalty-scale}. Then \eqref{local:parameters} and \eqref{local:contact-scale} give
\[
 \delta\lesssim\frac{\log(2+T)}{T\delta^{14}}
       +\frac{\ell}{P}\frac{\eta}{t}+\bigg(\frac{\ell}{P}\bigg)^2\delta^{-4}
 \lesssim\delta^6\log(1/\delta)+\delta^{15}+\delta^{26}=o(\delta).
\]
This contradiction proves \eqref{local:mean}.
\end{proof}

\section{The global gradient bound}\label{sec:scale}

We use Proposition~\ref{prop:local} to control how much the average of $\nabla f$ changes from one scale to the next.
Suppose Proposition~\ref{prop:grad} fails. Along a sequence with $\lambda\to\infty$ let $\mathcal B=\|\nabla_g f\|_{L^q(M)}\to\infty$. To discard the initial average, we first show that $\|f\|_q=o(\mathcal B)$. By \eqref{eq:f}, Poincar\'e's inequality and Rellich compactness \cite[\S5.7]{Evans}, we may assume that $f/\mathcal B\to F$ in $L^q(M)$ with $\tavg{F}=0$. For fixed $r$, \eqref{eq:Ar} gives $\mathcal A_r(y)\lesssim_r\mathcal B$. Dividing \eqref{eq:direct} by $\mathcal B$ and using \eqref{eq:chart-pairing}, we obtain $\Delta_g F\ge0$ since $\mathcal B^{-\alpha}\to0$. Testing with $1$ gives $\Delta_g F=0$, so $F=0$ by connectedness.

Passing to a subsequence, fix a chart $\Omega\Subset \Omega'$ as in \eqref{eq:coordinates} whose partition cutoff $\zeta$ captures a fixed fraction of the gradient integral. Let $\omega\in C_c^\infty(\Omega')$ equal one near $\supp\zeta$ and extend $f_*=\omega f$ by zero. Since $\|f\|_{L^q(M)}=o(\mathcal B)$, we can let $\sigma_0\downarrow0$ slowly enough that
\begin{equation}\label{grad:small}
 \mathcal B^q\lesssim\int\zeta|\nabla f_*|^q\,\dd x,\qquad
 \|f_*\|_q=o(\sigma_0\mathcal B),\qquad \|\nabla f_*\|_q\lesssim\mathcal B .
\end{equation}
We take $\sigma_0\le r_0$ with $\omega=1$ on $D_{2\sigma_0}(x)$ for $x\in\supp\zeta$. Unqualified norms and integrals are on $\mathbb R^2$.

\subsection{Successive averages}
To telescope from scale $\sigma_0$ in \eqref{grad:small} down to zero, we choose each smoothed gradient to be an average of the next. Let $\kappa\in C_c^\infty(D_1)$ be a radial probability density positive on $D_{3/4}$ and let $\kappa_s=s^{-2}\kappa(\cdot/s)$. For $0<\vartheta\le2^{-10}$ and integers $0\le j\le i$ let
\begin{equation}\label{grad:chain}
 \sigma_j=\vartheta^j\sigma_0,\qquad A_j h=\kappa_{\sigma_j}*h,\qquad
 P_{j,i}=A_j\cdots A_{i-1}\quad(i>j),\qquad P_{j,j}=\mathrm{Id} .
\end{equation}
Let $P_{j,\infty}=\lim_{i\to\infty}P_{j,i}$. The kernels are Cauchy in each $C^m$ norm since adding factors from level $i$ on translates the first kernel by at most $2\sigma_i$, giving an error at most $2\sigma_i\|\nabla\kappa_{\sigma_j}\|_{C^m}$. For $j<i\le\infty$ the kernels have mass one, support in $D_{2\sigma_j}$ and upper bound $C\sigma_j^{-2}$. On $D_{\sigma_j/2}$ they are at least $c\sigma_j^{-2}$ since $2\sigma_{j+1}\le\sigma_j/4$.

Let $f_j=P_{j,\infty}f_*$ and $v_j=\nabla f_j$. Then $f_j\to f_*$ in $W^{1,q}$ by continuity of translations. By \eqref{grad:small} and differentiation of the first kernel,
\begin{equation}\label{grad:ends}
 v_j=A_jv_{j+1},\qquad \|v_j\|_q\lesssim\mathcal B,\qquad
 \|v_1\|_q\lesssim\sigma_1^{-1}\|f_*\|_q=o(\mathcal B)
\end{equation}
for fixed $\vartheta$.

Let $Q=(Q_j)_{j\ge0}$ record the $q$th moments of the increments, which we sum over finer scales with geometric weights. For a sequence $H=(H_i)_{i\ge0}$ of nonnegative functions let
\begin{equation}\label{grad:tail}
 Q_j(x)= A_j(|v_{j+1}(\cdot)-v_j(x)|^q)(x),\quad
 \mathcal T_j H=\sum_{i\ge j}2^{j-i}P_{j,i}H_i,\quad \mathcal N_j=(\mathcal T_j Q)^{1/q}.
\end{equation}
By Jensen's inequality and \eqref{grad:ends},
\begin{equation}\label{grad:qbound}
 \|Q_j\|_1\le2^q\|v_{j+1}\|_q^q\lesssim\mathcal B^q,\qquad
 \|Q_0\|_1=o(\mathcal B^q).
\end{equation}
The kernel bounds for $i>j$ give $\mathcal N_j<\infty$. To bound the tail after summing over finitely many scales, let $\delta_z h=h(\cdot+z)-h$. For each $f_*$, averaging the difference of two translates of $v_{j+1}$ gives
\begin{equation}\label{grad:qend}
 \|Q_j\|_1\le\sup_{|z|\le2\sigma_j}\|\delta_z v_{j+1}\|_q^q
 \le\sup_{|z|\le2\sigma_j}\|\delta_z\nabla f_*\|_q^q\longrightarrow0
 \qquad(j\to\infty)
\end{equation}
by convolution contraction and continuity of translations.

To compare several steps at once, we telescope the loss in Jensen's inequality. For $a,b\in\mathbb R^2$ and a differentiable convex function $\Phi\colon\mathbb R^2\to\mathbb R$ of at most $q$th power growth, let
\begin{equation}\label{grad:convex}
 D_\Phi(a,b)=\Phi(a)-\Phi(b)-\nabla\Phi(b)\cdot(a-b),\qquad
 J_i(\Phi)=A_i\Phi(v_{i+1})-\Phi(v_i).
\end{equation}
Let $J(\Phi)=(J_i(\Phi))_{i\ge0}$. Fix $x\in\mathbb R^2$, $j\ge0$ and let $b=v_j(x)$. Since $P_{j,i}v_i=v_j$ by \eqref{grad:ends}, averaging cancels the linear term of $D_\Phi$. Since $J_i(\Phi)\ge0$ and $\sum_{i>l}2^{j-i}=2^{j-l}$, \eqref{grad:tail} and Tonelli's theorem give
\begin{equation}\label{grad:tel}
 \sum_{i\ge j}2^{j-i}P_{j,i}(D_\Phi(v_i,b))(x)
 =\sum_{i\ge j}2^{j-i}\sum_{l=j}^{i-1}P_{j,l}J_l(\Phi)(x)
 =\mathcal T_j J(\Phi)(x).
\end{equation}
For $\Phi=|\cdot-b|^q$ the $(q-1)$-H\"older bound for $\nabla\Phi$ gives $D_\Phi(a,c)\lesssim |a-c|^q$. Averaging at $c=v_i(y)$ gives $J_i(\Phi)(y)\lesssim Q_i(y)$ independently of $b$. Keeping $i=j+k$ in \eqref{grad:tel} and using \eqref{grad:tail} yields
\begin{equation}\label{grad:center}
 P_{j,j+k}(|v_{j+k}-b|^q)(x)\lesssim 2^k \mathcal N_j(x)^q\qquad(k\ge1).
\end{equation}

\subsection{Decay of the increments}
To estimate $Q_{j+1}$, remove the slope $v_j(x)$ as in \eqref{eq:affine}, following an idea of OpenAI \cite[Lemma~3.3, Proposition~3.4 and Lemma~4.1]{OAI}. Above the wavelength we must meet the threshold in \eqref{local:parameters}. Below it the lower bound \eqref{eq:lower} permits a quadratic correction. For these two errors let
\begin{equation}\label{grad:scales}
 s_j=\sigma_j/32,\qquad \ell_j=\lambda s_j,\qquad e_j(x)=
 \begin{cases}s_j^q+\ell_j^{-q/2}(1+|v_j(x)|^q),&\ell_j\ge1,\\
 \ell_j^q,&\ell_j<1.\end{cases}
\end{equation}
\begin{lemma}\label{lem:decay}
For every $\varepsilon>0$ there are $0<\vartheta\le2^{-10}$ and $M_0\ge1$ such that for $x\in\supp\zeta$ and $j\ge0$,
\begin{equation}\label{grad:decay}
 \av{Q_{j+1}}{D_{s_j}(x)}\le\varepsilon(\mathcal N_j(x)^q+e_j(x))
 \quad\text{if } \mathcal N_j(x)+|v_j(x)|\ge M_0.
\end{equation}
\end{lemma}
\begin{proof}
Let $s=s_j$, $\ell=\ell_j$ and $b=v_j(x)$ with $\mathcal N_j(x)+|b|\ge M_0$. Use \eqref{eq:affine} with $y=x$ and $r=s$, extending $\widetilde f$ to $D_{12}$ by the same formula. Let
\[
 g_k(X)=s^{-1}(f_{j+k}(x+sX)-c_s(x))-b\cdot X,\qquad k\ge1.
\]
Then $g_k\to\widetilde f$ in $W^{1,q}(D_{12})$ as $\omega=1$ on $D_{2\sigma_j}(x)$. Since $12s<\sigma_j/2$, the kernel lower bound and \eqref{grad:center} give
\begin{equation}\label{grad:rescaled}
 \|\nabla g_k\|_{L^q(D_{12})}\lesssim2^{k/q}\mathcal N_j(x),\qquad
 g_k=\kappa_{32\vartheta^k}*g_{k+1},
\end{equation}
where the identity follows from \eqref{grad:chain} since radial averages preserve affine functions.

To obtain the translation estimate \eqref{eq:R}, let $d_k=g_{k+1}-g_k$. By \eqref{grad:rescaled} and integration along segments,
\begin{equation}\label{grad:increment}
 \|\delta_z d_k\|_{L^q(D_4)}
 \le\min\{2\|d_k\|_{L^q(D_8)},|z|\|\nabla d_k\|_{L^q(D_8)}\}
 \lesssim 2^{k/q}\min\{\vartheta^k,|z|\}\mathcal N_j(x)
\end{equation}
for $|z|\le4$, since the average in \eqref{grad:rescaled} gives
\[
 \|d_k\|_{L^q(D_8)}\le32\vartheta^k\|\nabla g_{k+1}\|_{L^q(D_{12})}.
\]
Since $\min\{\vartheta^k,|z|\}\le\vartheta^{k/5}|z|^{4/5}$ and $2^{1/q}\vartheta^{1/5}\le1/2$, we can sum \eqref{grad:increment} in $\widetilde f=g_1+\sum_{k\ge1}d_k$ using \eqref{grad:rescaled} for $g_1$. Since $\av{\widetilde f}{D_2}=0$ by \eqref{eq:affine}, averaging differences over $D_2$ gives
\begin{equation}\label{grad:translation}
 \|\widetilde f\|_{L^1(D_2)}+
 \sup_{0<|z|\le4}|z|^{-4/5}\|\delta_z\widetilde f\|_{L^q(D_4)}\lesssim \mathcal N_j(x).
\end{equation}
Let $t=C(\mathcal N_j(x)+e_j(x)^{1/q})$ and $S=t+|b|$, with $C\ge1$ large independently of $\vartheta$. For $\ell\ge1$, \eqref{eq:metric-error}, \eqref{grad:scales} and \eqref{grad:translation} verify \eqref{local:parameters} and \eqref{eq:R}. Proposition~\ref{prop:local} gives a subharmonic $h$ on $D_2$ with $\|\widetilde f-h\|_{L^1(D_2)}\lesssim tS^{-\alpha}$. For $\ell<1$, \eqref{eq:lower} gives $\Delta_X\widetilde f\ge-C\ell$, so let $h=\widetilde f+C\ell|X|^2$. In either case $\|h\|_{L^1(D_2)}\lesssim t$.

To bound translations of $\nabla h$, let $\Gamma=(2\pi)^{-1}\log|\cdot|$. Scaling and rotation give
\begin{equation}\label{grad:fund}
 \|\delta_z\nabla\Gamma\|_{L^q(\mathbb R^2)}=C_q|z|^{2/q-1},
\end{equation}
since for $|z|=1$ the difference is locally in $L^q$ and is $O(|X|^{-2})$ at infinity. Let $\nu=(\Delta h)|_{D_{7/4}}$. Testing $\Delta h\ge0$ against a nonnegative cutoff for $D_{7/4}$ in $D_2$ gives $\nu(D_{7/4})\lesssim t$. Thus $\|\Gamma*\nu\|_{L^1(D_{7/4})}\lesssim t$. By Riesz decomposition \cite[\S\S4.3--4.4]{AG} and interior estimates \cite[\S2.2.3, Theorem~7]{Evans}, $h-\Gamma*\nu$ is harmonic on $D_{7/4}$ with Hessian $O(t)$ on $D_{3/2}$. By \eqref{grad:fund},
\begin{equation}\label{grad:potential}
 \|\delta_z\nabla h\|_{L^q(D_{5/4})}
 \le C_q|z|^{2/q-1}\nu(D_{7/4})+Ct|z|
 \lesssim t|z|^{2/q-1}\qquad (|z|\le1/8).
\end{equation}

Let $\Psi$ be the convolution of the kernels $\kappa_{32\vartheta^k}$ for $k\ge2$. By \eqref{grad:chain}, $g_2=\Psi*\widetilde f$ on $D_{1+32\vartheta}$. The kernel has mass one, support in $D_{64\vartheta^2}$ and $\|\nabla\Psi\|_\infty\lesssim\vartheta^{-6}$ by the first factor. Thus for $\ell\ge1$, \eqref{eq:near} gives
\[
 \|\nabla(\Psi*(\widetilde f-h))\|_{L^\infty(D_{1+32\vartheta})}
 \lesssim\vartheta^{-6}\|\widetilde f-h\|_{L^1(D_2)}\lesssim\vartheta^{-6}t S^{-\alpha}.
\]
For $\ell<1$ the gradient of the quadratic correction changes by $O(\ell\vartheta)$ for $|z|\le32\vartheta$. Rescaling \eqref{grad:tail} gives
\[
 Q_{j+1}(x+sX)=\int\kappa_{32\vartheta}(z)
 |\nabla g_2(X+z)-\nabla g_1(X)|^q\,\dd z .
\]
By \eqref{grad:rescaled}, $\nabla g_1(X)$ is the average of $\nabla g_2(X+z)$ against the same kernel. Subtracting $\nabla g_2(X)$ from both terms and applying Jensen's inequality and \eqref{grad:potential} under convolution gives
\[
 \av{Q_{j+1}}{D_s(x)}^{1/q}
 \lesssim\sup_{|z|\le32\vartheta}\|\delta_z\nabla g_2\|_{L^q(D_1)}
 \le(C\vartheta^{2/q-1}+C_\vartheta S^{-\alpha}\mathbf1_{\{\ell\ge1\}})t .
\]
Here $32\vartheta\le1/8$ and $1+64\vartheta^2\le5/4$. Since $2/q-1>0$ by \eqref{eq:exponents} and $S\ge M_0$, this proves \eqref{grad:decay} by choosing $\vartheta$ first and then $M_0$.
\end{proof}

\subsection{Summing the increments}
\begin{proof}[Proof of Proposition~\ref{prop:grad}]
Let $0<\varepsilon<1/8$ and choose $\vartheta,M_0$ by Lemma~\ref{lem:decay}. To control small gradients, extend the power function linearly beyond a fixed radius. For $R\ge1$ and $v\in\mathbb R^2$ let
\begin{equation}\label{grad:cutoff}
 F_R(v)=\begin{cases}
 |v|^q,&|v|\le2R,\\
 (2R)^q+q(2R)^{q-1}(|v|-2R),&|v|>2R,
 \end{cases}
 \qquad \chi(v)=\min\{1,(|v|/R-1)_+\}.
\end{equation}
Let $G=J(F_R)$, so $G_i=J_i(F_R)\ge0$ by \eqref{grad:convex}. By \eqref{grad:small}, \eqref{grad:ends} and \eqref{grad:cutoff}, telescoping and compact support give
\begin{equation}\label{grad:G}
 \sum_{i\ge0}\int G_i
 \le\int F_R(\nabla f_*)\le q(2R)^{q-1}\|\nabla f_*\|_1
 \lesssim_R\mathcal B=o(\mathcal B^q).
\end{equation}
To compare the cutoff values in \eqref{grad:cutoff} at $a,b\in\mathbb R^2$, let $r=\min\{|a|,2R\}$ and $s=\min\{|b|,2R\}$. Since the radial derivative is nonnegative and constant beyond $2R$, aligning the vectors and truncating their lengths at $2R$ can only decrease the remainder. Using $(t^q)''\ge q(q-1)(2R)^{q-2}$ on $(0,2R)$ gives
\begin{equation}\label{grad:gap}
 D_{F_R}(a,b)\ge r^q-s^q-qs^{q-1}(r-s)
 \gtrsim R^{q-2}(r-s)^2\ge R^q|\chi(a)-\chi(b)|^2 .
\end{equation}

To detect large gradients anywhere in the averaging disk, let $w_i(x)=\sup_{D_{\sigma_i}(x)}\chi(v_{i+1})$ and $Y=(w_i^2Q_i)_{i\ge0}$. By \eqref{grad:ends}, $w_i\ge\chi(v_i)$. Where $w_i<1$, all vectors in the average have length at most $2R$, so $Q_i\le(4R)^q$ and $J_i(|\cdot|^q)=G_i$. Where $w_i=1$, $Y_i=Q_i$. Hence for $0\le \theta\le1$,
\begin{equation}\label{grad:bound}
 J_i(|\cdot|^q)\lesssim Y_i+G_i,\qquad
 \theta^2 Q_i\le 2Y_i+C R^q|\theta-\chi(v_i)|^2 .
\end{equation}

Fix $x\in\supp\zeta$ and $j\ge0$. Let $b=v_j(x)$ and $c=v_{j+2}(y)$ where $|v_{j+2}|$ is maximal on $\overline D_{2s_j}(x)$. Since $\kappa_{\sigma_{j+2}}(y-\cdot)$ is supported in $D_{\sigma_j/2}(x)$ and bounded by $C_\vartheta\sigma_j^{-2}$, the kernel lower bound and Jensen's inequality give $\Phi(c)\lesssim_\vartheta P_{j,j+3}(\Phi(v_{j+3}))(x)$ for nonnegative convex $\Phi$. Taking $\Phi=|\cdot-b|^q$ and $\Phi=D_{F_R}(\cdot,b)$ in turn, \eqref{grad:center} and \eqref{grad:tel} give
\begin{equation}\label{grad:max}
 |c-b|\le C_\vartheta \mathcal N_j(x),\qquad D_{F_R}(c,b)\lesssim_\vartheta\mathcal T_j G(x).
\end{equation}
Fix $R>(1+C_\vartheta)M_0$ with $C_\vartheta$ from \eqref{grad:max} and let $\theta=\chi(c)$. Then $\theta>0$ implies $\mathcal N_j(x)+|b|\ge M_0$, and $w_{j+1}\le \theta$ on $D_{s_j}(x)$ since $\sigma_{j+1}\le s_j$. By \eqref{grad:gap},
\[
 R^q|\theta-\chi(v_i)|^2\lesssim D_{F_R}(c,b)+D_{F_R}(v_i,b).
\]
Apply $\mathcal T_j$ to the second inequality in \eqref{grad:bound} with this same $\theta$ at every scale. By \eqref{grad:tail}, \eqref{grad:tel} and \eqref{grad:max}, at $x$ we obtain
\begin{equation}\label{grad:theta}
 \theta^2 \mathcal N_j^q\le2\mathcal T_jY+C\big(D_{F_R}(c,b)+\mathcal T_jG\big)
 \le 2\mathcal T_jY+C_\vartheta\mathcal T_j G .
\end{equation}
If $\theta>0$, multiply \eqref{grad:decay} by $\theta^2$ and apply \eqref{grad:theta}. If $\theta=0$, $Y_{j+1}=0$ on the disk. Thus
\begin{equation}\label{grad:weighted}
 \av{Y_{j+1}}{D_{s_j}(x)}
 \le \varepsilon(2\mathcal T_jY+e_j)(x)+C_\vartheta\mathcal T_jG(x).
\end{equation}

For $h\in L^1(\mathbb R^2)$ and any probability average $A$ of translations by at most $2\sigma_j$, moving $A$ onto $\zeta$ gives
\begin{equation}\label{grad:move}
 \left|\int\zeta(Ah-h)\right|\le2\sigma_j\|\nabla\zeta\|_\infty\|h\|_1 .
\end{equation}
By \eqref{grad:ends} and \eqref{grad:qbound}, $\|v_i\|_q^q+\|Y_i\|_1\lesssim\mathcal B^q$. Thus by \eqref{grad:move} the total error from removing the disk averages, the $P_{j,i}$ in $\mathcal T_jY$ and the $A_j$ in the final sum is at most
\[
 C\mathcal B^q\sum_{j\ge0}\sigma_j\bigg(1+\sum_{i\ge j}2^{j-i}\bigg)
 \lesssim\sigma_0\mathcal B^q=o(\mathcal B^q).
\]
For integers $m\ge0$ let $\mathcal E_m=\sum_{i=0}^m\int\zeta Y_i$. Since $\sum_{j=0}^i2^{j-i}\le2$ and $\sum_{j=0}^m\sum_{i>m}2^{j-i}\le2$, \eqref{grad:tail}, \eqref{grad:G} and $0\le Y_i\le Q_i$ give
\begin{equation}\label{grad:cutoff-sums}
 \begin{aligned}
 \sum_{j=0}^m\int\zeta\mathcal T_jY
 &\le 2\mathcal E_m+2\sup_{i>m}\|Q_i\|_1+o(\mathcal B^q),\\
 \sum_{j\ge0}\int\mathcal T_jG&\le 2\sum_i\int G_i=o(\mathcal B^q).
 \end{aligned}
\end{equation}
By \eqref{grad:chain}, \eqref{grad:ends} and \eqref{grad:scales},
\begin{equation}\label{grad:errors}
 \sum_j\int\zeta e_j\lesssim\mathcal B^q
 \bigg(\sum_j s_j^q+\sum_{\ell_j\ge1}\ell_j^{-q/2}
                       +\sum_{\ell_j<1}\ell_j^q\bigg)\lesssim\mathcal B^q
\end{equation}
independently of $\vartheta\le2^{-10}$. Sum \eqref{grad:weighted} against $\zeta$ for $0\le j\le m$. By \eqref{grad:move}, \eqref{grad:cutoff-sums}, \eqref{grad:errors} and $\|Y_0\|_1=o(\mathcal B^q)$ from \eqref{grad:qbound},
\[
 (1-4\varepsilon)\mathcal E_m
 \le4\varepsilon\sup_{i>m}\|Q_i\|_1+C\varepsilon\mathcal B^q+o(\mathcal B^q).
\]
The last error is independent of $m$. Letting $m\to\infty$ for each $f_*$ and using \eqref{grad:qend} yields
\begin{equation}\label{grad:upper}
 \sum_i\int\zeta Y_i\le C\varepsilon\mathcal B^q+o(\mathcal B^q).
\end{equation}
Finally, telescoping \eqref{grad:convex} with \eqref{grad:move} and \eqref{grad:ends} gives
\[
 \sum_{j=0}^m\int\zeta J_j(|\cdot|^q)
 =\int\zeta\big(|v_{m+1}|^q-|v_0|^q\big)+O(\sigma_0\mathcal B^q).
\]
Since $v_{m+1}\to\nabla f_*$ in $L^q$ and $\|v_0\|_q=o(\mathcal B)$, \eqref{grad:small}, \eqref{grad:G}, \eqref{grad:bound} and \eqref{grad:upper} yield
\[
 \mathcal B^q\lesssim\int\zeta|\nabla f_*|^q
 \lesssim\sum_j\int\zeta(Y_j+G_j)+o(\mathcal B^q)
 \lesssim\varepsilon\mathcal B^q+o(\mathcal B^q).
\]
The implied constant is independent of $\varepsilon$. Fix $\varepsilon$ small and let $\mathcal B\to\infty$ for a contradiction.
\end{proof}

\subsection*{Declarations}
Data sharing is not applicable to this article as no datasets were generated or analyzed during the current study.
The authors have no relevant financial or non-financial interests to disclose.
The authors formulated the research questions and guided the development of the proofs.
They used ChatGPT (OpenAI) to assist in exploring possible arguments, checking proof details and refining the exposition.
The authors take full responsibility for the mathematical results and proofs presented in this article.

\end{document}